\documentclass[11pt]{article}
\usepackage{verbatim}

\usepackage[T1]{fontenc}
\usepackage[utf8]{inputenc}

\usepackage{natbib}
\usepackage{tikz}
\usetikzlibrary{arrows.meta,fit,backgrounds,calc}

\usepackage{lmodern}

\usepackage{microtype}

\usepackage[
    a4paper,
    left=1.1in,
    right=1.1in,
    top=1.25in,
    bottom=1.25in
]{geometry}

\usepackage{amsmath,amssymb,amsfonts,amsthm}
\usepackage[mathscr]{euscript}

\usepackage{graphicx}
\usepackage{subcaption}
\usepackage{multirow}
\usepackage{tablefootnote}
\usepackage[ruled,noline]{algorithm2e}

\usepackage{xspace}
\usepackage{enumitem}
\usepackage{setspace}
\usepackage{framed}
\usepackage{xcolor}

\usepackage[
    colorlinks=true,
    linkcolor=blue,
    urlcolor=blue,
    citecolor=black,
    breaklinks=true
]{hyperref}
\usepackage{cleveref}

\usepackage{titlesec}

\titleformat{\section}
{\normalfont\large\bfseries}
{\thesection.}
{0.5em}
{}

\titleformat{\subsection}
{\normalfont\normalsize\bfseries}
{\thesubsection}
{0.5em}
{}

\titleformat{\subsubsection}
{\normalfont\normalsize\bfseries}
{\thesubsubsection}
{0.5em}
{}

\titlespacing*{\section}
{0pt}{1.5ex}{0.5ex}

\titlespacing*{\subsubsection}
{0pt}{1.5ex}{0.5ex}

\titlespacing*{\subsection}
{0pt}{1ex}{-1ex}

\titlespacing*{\subsubsection}
{0pt}{1ex}{-1ex}

\setlist[itemize]{
    topsep= -0.5em,     
    itemsep=0.2em,    
    parsep=0pt,       
    partopsep=0pt
}

\theoremstyle{plain}
\newtheorem{theorem}{Theorem}[section]
\newtheorem{proposition}[theorem]{Proposition}
\newtheorem{lemma}[theorem]{Lemma}
\newtheorem{corollary}[theorem]{Corollary}

\theoremstyle{definition}
\newtheorem{definition}{Definition}[section]
\newtheorem{example}{Example}[section]
\newtheorem{assumption}{Assumption}

\theoremstyle{remark}

\theoremstyle{definition}
\newtheorem*{eg}{Example}

\newcommand{\R}{\mathbb{R}}
\newcommand{\W}{\mathbb{W}}
\newcommand{\E}{\mathbb{E}}
\renewcommand{\P}{\mathbb{P}}

\newcommand{\T}{\mathbb{T}}
\newcommand{\HH}{\mathbb{H}}

\newcommand{\vaff}{V_{\mathrm{aff}}}

\makeatletter
\def\@maketitle{
  \newpage
  \begin{center}

    {\Large \bfseries \@title \par}

    \vskip 0.8em

    {\large
    \begin{tabular}{c@{\hspace{2cm}}c}

      \begin{tabular}{c}
      {\small Karthyek Murthy} \\
      {\small University of Southern California} \\
      {\small \texttt{karthyek@usc.edu}}
      \end{tabular}

      &

      \begin{tabular}{c}
     {\small Divya Padmanabhan} \\
      {\small Indian Institute of Technology Goa} \\
      {\small \texttt{divya@iitgoa.ac.in}}
      \end{tabular}

    \end{tabular}

    \par}

    \vskip 0.5em

  \end{center}
}
\makeatother

\title{
Optimality of Affine Policies in\\
Distributionally Robust Constrained Linear Control
}

\author{}
\date{}

\begin{document}

\maketitle

\begin{abstract}
This paper studies when affine policies are optimal in distributionally
robust control problems with linear system dynamics and constrained action spaces. We identify \textit{column-wise decomposability} of the distributional ambiguity sets  as a transparent  condition that ensures the worst-case continuation operator is affinity-preserving. We demonstrate that this structural property, when combined with the coordinate-wise decomposable action spaces of Ning and Sobel~\citeyearpar{affinemdp}, guarantees the existence of an optimal affine policy. The coefficients of this optimal policy can be computed through explicit lower-dimensional recursions in finite-horizon problems. To the best of our knowledge, this is the first general affine-optimality result for multistage distributionally robust control when actions are constrained by the system state. We illustrate the framework's applicability with dual reformulations for moment-based, Wasserstein, and Kullback--Leibler ambiguity sets.\\

\noindent
\textbf{Keywords:} Distributionally robust optimization, stochastic optimal control, linear dynamics, dynamic programming principle, affine policies.
\end{abstract}

\section{Introduction}
\label{sec:Introduction}
\noindent
In a broad range of planning and operational problems, decisions must adapt to uncertainty as it unfolds. Examples include energy storage and commodity trading~\citep{nadarajahSecomandi2018merchant}, transportation and fleet management~\citep{simaoEtAl2009fleet}, financial trading~\citep{boydEtAl2017trading}, and production
planning~\citep{graves2011uncertainty,higleKempf2010production}. Dynamic programming provides a general framework for characterizing optimal decisions in these settings, but does not by itself ensure efficient computation or readily interpretable policies. Many such models, however, possess substantial mathematical structure: state evolution follows linear balance equations, rewards are affine, and availability, capacity, and budget restrictions impose linear constraints on decisions. This raises a fundamental question: under what conditions does the presence of such mathematical structure permit restriction to simple policy classes, such as affine policies, without loss of optimality? 

This paper is devoted to addressing this question in multistage distributionally robust control problems in which feasible actions are constrained by the system state.
Specifically, we consider the problem of maximizing the expected cumulative reward in controlling a system with linear dynamics 
\begin{align}
    S_{t+1} = W^s_t S_t + W^a_t a_t + W^o_t,
    \label{eq:affine_mdp_states}
\end{align}
where $S_t \in \mathbb{R}^n_+$ denotes the controllable system state and $a_t \in \mathbb{R}^m$ denotes the control action at time $t \in \{0,1,2,\ldots\}$. The coefficient matrices $W^s_t \in \mathbb{R}^{n \times n}$ and $W^a_t \in \mathbb{R}^{n \times m}$, together with the vector $W^o_t \in \mathbb{R}^n$, determine the state transition. Some or all of the coefficients in $W_t  = [W_t^s, W_t^a, W_t^o]$ are random. Their distribution may depend on an observed exogenous Markov chain $\{E_t\}_{t \geq 0},$ which takes values in a state space \(\Omega\) and whose evolution is unaffected by the controller’s actions. The reward from taking action \(a\) in state $(s,e)$ is $r(s,e,a)$, which is affine in $(s,a)$ for each \(e\in\Omega\).  The coefficient
distributions governing \eqref{eq:affine_mdp_states} and  the reward coefficients need not feature any affine dependence on the exogenous environment $e$.

Given that the combined system is in state $(S_t,E_t)=(s,e)$ at time $t\in\{0,1,2,\ldots\}$, the decision-maker is constrained to select an action $a_t$ based on the information available up to time $t$ from the feasible set
\begin{align}
    \mathcal{A}_{s,e}
    = \{x\in\mathbb{R}^m: Ax\leq Bs+c_e\},
    \label{eq:action_set}
\end{align}
that depends on the system state $(s,e).$ Here $A\in\R^{d\times m}$ and $B\in\R^{d\times n}$ are fixed
matrices, and $c_e:=c(e)$ for a mapping $c:\Omega\to\R^d$.
These constraints capture restrictions such as production quantities being limited by available capacity or harvest quantities being bounded by the current stock.  The framework thus accommodates state-dependent operational constraints essential to the settings of interest.  

The presence of such state-dependent constraints distinguishes our setting from the commonly studied \textit{linear-quadratic control} formulations \citep[e.g.,][]{kalman1960optimal,Yang2023,tacskesen2023distributionally,lanzettiEtAl2024optimality}, which typically involve unconstrained action spaces and instead regulate control effort through quadratic costs.

Conventionally, evaluating a policy or optimizing over policies for this model requires specifying the joint distribution of the random coefficients governing the system dynamics as a critical input. Limited trajectory data, however, may leave substantial ambiguity about the joint distribution of the many entries of $W_t=[W_t^s,W_t^a,W_t^o]$, unless additional simplifying assumptions about dependence or distributional form are imposed. In light of this difficulty, we  adopt a \textit{distributionally robust control} approach \citep[e.g.,][]{SHAPIRO_LI_ORL, tacskesen2023distributionally, wang2025learningoptimaldistributionallyrobust}, seeking a policy that maximizes the guaranteed expected cumulative reward uniformly over all joint distributions deemed plausible for the system coefficients $\{W_t\}_{t\geq 0}$ in light of the available data.

Computing policies that deliver such robust guarantees, however, remains challenging, as distributional robustness introduces an optimization over probability distributions alongside the optimization over control actions. This brings the structural question posed earlier into sharper focus: under what conditions can simple policies that are interpretable in the endogenous system state $S_t$ attain the distributionally robust optimum? 

The difficulty is structural as well as computational: optimization over probability distributions, as well over actions, typically destroy affine continuation values, even under linear dynamics and rewards. Exact affine optimality therefore calls for substantial structural conditions on the ambiguity sets and action spaces. Results identifying such conditions and establishing affine optimality nevertheless carry both practical and conceptual value.  First, they identify settings in which exact optimal policies can be computed with significantly lower complexity. Second, they offer insight into when and why simple policy classes can perform effectively, even when such policies are not optimal.

\subsection*{Main contributions}
To address this question of when affine state-feedback policies are optimal, we build on the dynamic-game framework developed in \cite{SHAPIRO_LI_ORL,wang2025learningoptimaldistributionallyrobust}, extending it to incorporate state-dependent action constraints. We verify the corresponding dynamic programming principle (DPP; Proposition \ref{prop:DPP}), which expresses the multistage control problem as a sequence of one-period Bellman optimization problems. Specifically, given a time horizon $T$ and when $\tau$ periods are remaining, the DPP identifies the optimal value and optimal action from the one-period problem   
\begin{align}
   v_{\tau}(s,e)
&:=\sup_{a\in\mathcal A_{s,e}}
\bigl\{r(s,e,a)+\gamma \HH [v_{\tau-1}](s,e,a)\bigr\}, \quad \tau = 1,\ldots, T,    
\label{eq:DPP-Intro-1}
\end{align}
which combines the instantaneous reward $r(s,e,a)$ with the discounted worst-case expected future reward defined in terms of 
\begin{align}
    \HH [v](s,e,a)
&:=\inf_{Q\in\mathcal Q(e)}
\mathbb E_Q\!\left[
v(S_{t+1},E_{t+1})
\,\middle|\,
S_t=s,E_t=e,a_t=a
\right].
\label{eq:DPP-Intro-2}
\end{align}
for any function $v$ defined on the state-space for $(S_t, E_t)_{t \geq 0},$ discount factor $\gamma\in(0,1]$, and suitably formulated distributional uncertainty $\mathcal Q(e)$. Within this framework, we make the following main contributions.

\noindent
\textbf{1) Structural conditions for affinity preservation by $\HH$.} Our first main contribution is to identify \textit{column-wise decomposability} of the distributional ambiguity sets for the coefficients $W_t$ as a key structural condition for affine optimality. Specifically, column-wise decomposability requires the restrictions defining the ambiguity set to apply separately to individual columns of $W_t=[W_t^s,W_t^a,W_t^o]$, while allowing dependence among these coefficients and arbitrary distributional restrictions within each column. In turn, this decomposability ensures the distributionally robust expectation operator $\HH[v]$, defining the DPP in \eqref{eq:DPP-Intro-1}--\eqref{eq:DPP-Intro-2}, preserves affine continuation values within each action orthant. This is shown in Theorem \ref{thm:affine-continuation} for moment-based ambiguity sets, and extended further in Section \ref{sec:beyond-moments} to more general ambiguity sets, including those based on Wasserstein distances and KL-divergences. 

An inquiry into whether this column-wise decomposability is necessary reveals a tight characterization governing affinity preservation: the adversary’s worst-case choices for individual coefficient columns must be simultaneously attainable under a common admissible joint distribution; see Proposition \ref{prop:common-worst-law}. We demonstrate how cross-column moment constraints readily violate this tight requirement and produce non-affine optimal policies even in elementary one-dimensional instances. Column-wise decomposability thus emerges as a novel structural condition for affinity preservation in distributionally robust optimization, stemming from this search for multistage  formulations admitting optimal affine policies.

\noindent
\textbf{2) Affine optimal policies and lower-dimensional recursions.} Equipped with the affinity-preserving distributional ambiguity structure identified above, we use the decomposable action geometry introduced in \cite{affinemdp} to establish that the Bellman optimization in \eqref{eq:DPP-Intro-1} is affinity-preserving (Theorem \ref{thm:closure-Bellman-Operator}). As a consequence, the optimal value function for the proposed distributionally robust control model is affine in the endogenous state $S_t$ (Theorem \ref{thm:worst_case_value_fn}). We characterize its coefficients through explicit lower-dimensional recursions and construct an optimal affine policy from the same recursions (Corollary \ref{cor:affine-optimal-policy}). Consequently, the distributionally robust optimal values and policies can be computed without suffering the curse of dimensionality due to the endogenous state space.  When the exogenous Markov chain has a finite state space $\Omega$, the optimal value function is determined by an exact recursion for its $(n+1)|\Omega|$ affine coefficients. To the best of our knowledge, this is the first general affine-optimality result for multistage distributionally robust control in which feasible actions are constrained by the system state. 

\tikzset{
  hyp/.style={draw=violet!60, fill=violet!7, rounded corners=2pt,
    align=center, font=\scriptsize, minimum width=3.4cm,
    minimum height=0.95cm, inner sep=2pt},
  res/.style={draw=teal!70!black, fill=teal!7, rounded corners=2pt,
    align=center, font=\scriptsize, minimum width=2.1cm,
    minimum height=1.3cm, inner sep=3pt},
  resn/.style={res, minimum width=3.6cm},
  cex/.style={resn, draw=orange!80!black, fill=orange!8, dashed},
  imp/.style={-{Stealth[length=2mm]}, thick, draw=black!70},
  reuse/.style={-{Stealth[length=2mm]}, dashed, draw=black!55},
  tag/.style={font=\scriptsize\itshape, text=black!65},
}

\begin{figure}[t]
\centering
\begin{tikzpicture}[x=1cm, y=1cm]
  \node[hyp] (C) at (0, 0)
    {
     Distributional ambiguity is\\  
     column-wise decomposable\\
     \textbf{[Definitions \ref{defn:decomp-moments}, \ref{def:column-marginal-decomposability}]}};
  \node[hyp] (D) at (0, -1.9)
    {Decomposable \\
    action-space geometry of\\ \cite{affinemdp}};
 
  \node[res] (T41) at (5, 0)
    {
 $\HH[\cdot]$ is affinity-preserving \\in every action orthant\\ \textbf{[Theorems~\ref{thm:affine-continuation}, \ref{thm:column-marginal-affinity}]}  };
  \node[res] (T42) at (5, -1.9)
    {
     Bellman-optimization in \eqref{eq:DPP-Intro-1}\\ is affinity-preserving
     \\ \textbf{[Theorem~\ref{thm:closure-Bellman-Operator}]}};
  \node[res] (T43) at (10, -1.9)
    {
     Affine optimal value \& optimal policy\\
     with explicit coefficient recursions\\
     \textbf{[Theorem~\ref{thm:worst_case_value_fn},
Corollary~\ref{cor:affine-optimal-policy}]} 
     };
 
  \node[circle, draw=black!70, fill=white, minimum size=4mm,
    inner sep=0pt, font=\small] (J) at (2.4, -1.9) {$+$};
  \draw[imp] (C)   -- (T41);
  \draw[imp] (D.east) -- node[midway,below,font=\scriptsize,inner sep=4pt] {\textbf{(2)}}  (J.west);
  \draw[imp] (T41.south) -- ++(0,-0.25) -| node[pos=0.8,right,font=\scriptsize,inner sep=1pt] {\textbf{(1)}} (J.north);
  \draw[imp] (J.east) -- (T42.west);
  \draw[imp] (T42) -- (T43);
 
  \begin{scope}[shift={(7.4,0)}]
    \node[hyp, minimum width=0.35cm, minimum height=0.3cm] at (0.2,0) {};
    \node[anchor=west, font=\scriptsize] at (0.5,0) {Structural condition};
    \node[res, minimum width=0.35cm, minimum height=0.3cm] at (0.2,-0.5) {};
    \node[anchor=west, font=\scriptsize] at (0.5,-0.5) {Consequence for affine optimality};
  \end{scope}
\end{tikzpicture}
\caption{A schematic of how the structural requirements on the distributional ambiguity set and the action-space geometry translate to affine-optimality. (1) Column-wise decomposability first ensures affinity preservation by $\HH$, which in turn is an enabler for (2) the decomposable action geometry to preserve affinity through Bellman optimization.}
\label{fig:assumptions}
\end{figure}
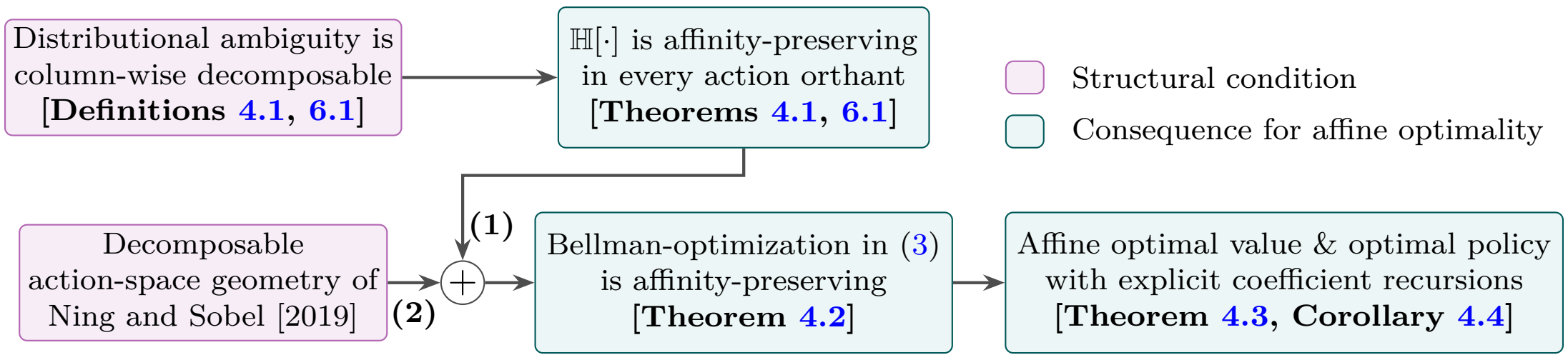

\noindent
\textbf{3) Tractable reformulations for evaluating the coefficient recursions.} Evaluating the optimal policy's coefficient recursions requires solving one-stage  distributionally robust optimization (DRO) problems formulated in terms of the joint distribution of a single coefficient column and the exogenous transition, whose marginal distribution is prescribed. For finite exogenous state spaces and rectangular coefficient support, the resulting formulations reduce to a linear program with mean-absolute-deviation restrictions for the coefficients of $W_t,$ and to semidefinite programs in case of mean-variance restrictions. This tractability also accommodates cross-moment information within a column: when the corresponding restrictions separate into blocks of at most two entries, we show that the resulting problems admit exact semidefinite reformulations of polynomial size (Theorem \ref{thm:overlap_sdptheorem}). Beyond moment-based ambiguity, we  derive dual representations of the coefficient operators for column-wise Wasserstein and KL ambiguity counterparts in Theorems~\ref{thm:wasserstein-affine-optimality} and \ref{thm:kl-affine-optimality}, respectively.

The remainder of this paper is organized as follows. 
Section~\ref{sec:literature-review} reviews the related literature. Sections~\ref{sec:control-formulation}--\ref{sec:beyond-moments} develop the control formulation, affine-optimality theory, and tractable reformulations. 
Section~\ref{sec:simulation} presents a numerical study and 
Section \ref{sec:proofs} presents the main proofs. The appendices contain technical regularity arguments and counterexamples.

\section{Related literature}
\label{sec:literature-review}
Our work builds on the literature on affine-policy optimality in stochastic, robust, and distributionally robust optimization paradigms, and on robust dynamic programming. 

\noindent 
\textbf{Affine decision rules and two-stage optimality.} Affine decision rules express recourse decisions as affine functions of revealed uncertainty, thereby yielding finite-dimensional policy parameterization. 
Their computational appeal has motivated tractable formulations across optimization and control
\citep{charnes1958cost, bental2004adjustable,skaf2010affine,kuhn2011decision}, together with performance guarantees tied to problem dimension and uncertainty-set geometry
\citep{bertsimas2012power,bertsimas2015performance, vanparys2016control, elhousni2021optimality}; see \citet{delage2015multistage} for a broader review. A complementary literature identifies conditions under which affine restrictions incur no loss of optimality. In two-stage robust linear optimization, \citet{bertsimas2012power} establish exactness for simplex uncertainty sets, while \citet{gounaris2013robust} establish affine exactness for robust capacitated vehicle-routing formulations without requiring a particular uncertainty-set geometry. For two-stage DRO, \citet{georghiou2026optimality} identify recourse structures ensuring pointwise optimality of affine rules without restrictions on support geometry. Related exact reformulations based on lifted linear or affine rules arise in specific ambiguity models studied by \citet{ardestanijaafari2016robust,bertsimas2019adaptive} and \citet{long2024supermodularity}.

\noindent
\textbf{Affine optimality in multistage optimization.} Two-stage exactness does not automatically extend to multistage problems, as decisions must adapt to unfolding uncertainty while accounting for their effects on future recourse.
Considering robust optimization models, \citet{bertsimas2010optimality} establish affine optimality for a class of constrained scalar systems under box uncertainty, while \citet{iancu2013supermodularity} develop sufficient conditions based on convexity, supermodularity, and lattice structure. 
The easy affine MDP framework of \citet{affinemdp} provide the closest structural antecedent to our work. Assuming the  probability distribution to be known, they identify decomposable  action geometry as the  structural property that is critical for value functions and optimal policies to be affine in the endogenous state. Retaining their model dynamics and action geometry, we identify conditions on distributional ambiguity under which worst-case expectations preserve affine continuation values, allowing their affine-optimality framework to extend to distributionally robust control.

\noindent
\textbf{Affine structure in distributionally robust control and reinforcement learning.}
Linear-quadratic control provides a distinct class of affine-optimality results under distributional ambiguity. \citet{petersen2000minimax} derive minimax linear-quadratic-Gaussian controllers under relative-entropy constraints, while \citet{Yang2023} obtain affine policies for Wasserstein-penalized  control. \citet{tacskesen2023distributionally,lanzettiEtAl2024optimality,taşkesen2025} and \citet{nylof2026optimality} establish linear output-feedback optimality in Wasserstein-robust LQG formulations. 
These results concern unconstrained actions and quadratic objectives, in contrast to the state-dependent feasible actions and affine rewards
considered here. In the reinforcement learning literature, linear-MDP models assume that transition kernels and rewards are linear in prescribed state-action features \citet{jin2023provably}, which is an entirely different structural assumption from the linear state dynamics considered here. Distributionally robust extensions of this model in \citet{ma2022distributionally,liu2024offdynamics} identify ambiguity structures preserving  robust action-value functions that are linear in the features, thereby highlighting the computational significance of such simpler structure.

\noindent
\textbf{Robust dynamic programming.}
Robust dynamic programming reduces multistage problems to recursive one-period worst-case optimizations under suitable rectangularity conditions \citep{iyengar2005robust,nilim2005robust, xu_mannor_MOR, shapiro2016rectangular, 10.1287/moor.2022.1259}. See \citet {mannor2019data,grandclement2026compatible} for an account of these notions and their necessity. Without such structure, separate one-period minimizations may give the adversary more freedom than the original multistage formulation permits. For our treatment, we adopt the pioneering dynamic-game framework of \citet{LI_SHAPIRO_MP, SHAPIRO_LI_ORL,wang2025learningoptimaldistributionallyrobust}, in which the adversary selects an admissible disturbance distribution at each period in response to the observed state and action. With these sequential selections built into the formulation, the dynamic programming principle does not require a separate rectangularity assumption \citep[see][]{LI_SHAPIRO_MP}. We extend this framework to accommodate state-dependent action constraints and investigate the additional structure needed for the worst-case expectation operator $\HH$ to preserve affinity.
 
\noindent
\textbf{Exo-MDPs.}
Separating endogenous dynamics from action-independent exogenous inputs has been exploited to accelerate dynamic programming \citep{bray2019exogenous} and develop data-efficient policy learning \citep{sinclair2023hindsight,wan2024exogenous}. In markov decision processes with exogenous inputs (Exo-MDPs), known endogenous dynamics conditional on exogenous inputs allow historical input samples to inform decisions across different states and actions. This structure alone, however, has no relationship with affine optimality. In our model, we identify conditions for affine optimality in the endogenous state under distributional ambiguity, allowing the policy coefficients to depend arbitrarily on the observed exogenous state.

\section{Distributionally robust control formulation and dynamic programming}
\label{sec:control-formulation}
\subsection{Useful notation}
\label{sec:notation}
For any positive integer $k$, let $[k]=\{1,\ldots,k\}$, and let $[0]=\varnothing$. With $W_t=[W^s_t,W^a_t,W^o_t]$, the coefficient matrix $W_t$ belongs to $\R^{n\times(n+m+1)}$; its first $n$ columns are those of $W^s_t$, its subsequent $m$ columns are those of $W^a_t$, and its last column is $W^o_t$. Let $p := n+m+1.$ Then, in short,
\begin{align*}
    W_{t}^s = [W_t]_{\cdot,1:n}, \quad W_{t}^a = [W_t]_{\cdot,n+1:n+m} \quad W_{t}^o = [W_t]_{\cdot,p}.
\end{align*}
Let $\mathbb{W}$ be a compact subset of $\mathbb{R}^{n\times p}$ that contains all possible realizations of $W_t$.
For any subset $A \subset \R^k,$ let $\mathcal{P}(A)$ and $\mathcal{C}(A)$ denote, respectively, the collection of Borel probability distributions and the space of real-valued continuous functions on the closure of $A.$ We write $\operatorname{conv}(A)$ for the convex hull of $A$. For $x\in\R^k$ and $\rho>0$, let $B_\rho(x):=\{y\in\R^k:\lVert y-x\rVert<\rho\}$. Unless stated otherwise, $\mathcal{P}(A)$ is equipped with the topology of weak convergence. We use the terms \textit{set-valued mapping} and \textit{correspondence} interchangeably.

\subsection{System and reward dynamics}
\label{sec:sys-reward-dynamics}
For the discrete-time linear dynamical system in \eqref{eq:affine_mdp_states}, we assume that the sequence of coefficients $W_t=[W_t^s,W_t^a,W_t^o]$, $t\geq0$, is generated according to probability distributions  modulated by the exogenous context process $\{E_t\}_{t\geq0}$.
As described in the Introduction, $\{E_t\}_{t \geq 0}$ evolves as a Markov chain on a state space $\Omega$, independently of the controller's actions. In practice, $\Omega$ is often  finite or lower dimensional than the matrix-valued coefficients $W_t$. Defining 
\[\mathcal{H}_{t-1} = \{(S_k,E_k,a_k),(W_k^s,W_k^a,W_k^o): k = 0,\ldots,t-1\}\] as the history available after period $t-1$, the resulting sampling structure is formalized in Assumption~\ref{assume:cond-indep} below.
\begin{assumption}
    \label{assume:cond-indep}
    At any time \(t\in\{0,1,2,\ldots\}\), given the current state \((S_t,E_t)\), action \(a_t\), and a probability distribution \(Q_t\) for \((W_t,U_t)\) such that  \(U_t\) is uniformly distributed on \([0,1]\), 
    \begin{itemize}
        \item[(a)] the variables \((W_t,U_t)\) driving the state transition are sampled from \(Q_t\), conditionally independently of the history \(\mathcal H_{t-1}\); and 
       \item[(b)] \(E_{t+1}=F(E_t,U_t)\), where \(F:\Omega\times[0,1]\to\Omega\) is measurable; and
    \end{itemize}
\end{assumption}

Throughout, $\Omega$ is a standard Borel space; both the finite and compact
metric alternatives considered below satisfy this requirement. Observe that the functional representation of the exogenous transition in Assumption~\ref{assume:cond-indep}(b) entails no loss of generality: indeed, any time-homogeneous Markov chain on a standard Borel state space admits a measurable representation of the form \(E_{t+1}=F(E_t,U_t)\), where \(U_t\) is uniform on \([0,1]\); see {\cite[Proposition~8.6]{kallenberg2002foundations}}. The conventional assumption that \(\{W_t\}_{t\geq0}\) is i.i.d.\ is recovered as the special case in which the same fixed distribution is selected at every stage, with \(F\) being constant.

Similar to \eqref{eq:affine_mdp_states}, the controller's reward is  assumed to depend affinely on the current system state $S_t$ and the action $a_t$. Specifically, the reward $R_t$ obtained from taking action $a_t$ at time $t$ satisfies
\begin{align}
    R_t
   &= r(S_t,E_t,a_t) \nonumber \\
    &= r^s(E_t)\, S_t \;+\; r^a(E_t)\, a_t \;+\; r^o(E_t),
    \label{eq:affine_mdp_rewards}
\end{align}
where $r^s : \Omega \to \mathbb{R}^{1\times n}$, $r^a : \Omega \to \mathbb{R}^{1\times m}$, and $r^o : \Omega \to \mathbb{R}$ specify the affine reward coefficients that may optionally depend on the exogenous state $E_t.$

\begin{example}[Capacity-constrained production]
\label{eg:prod-planning}
Consider a production-planning problem with capacity constraints
(cf.\ \cite{affinemdp}) over $T$ time periods for a firm that manufactures
$M$ products using $N$ production facilities. Let $C_t^i\geq0$ denote the
available capacity at Facility~$i$, and let
$q_t^i=(q_{i1t},\ldots,q_{iMt})\in\R_+^M$ denote its production quantities
at time $t$. If $c_i\in\R_{++}^M$ is such that its $j$th component denotes
the capacity consumed at Facility~$i$ by producing one unit of Product~$j$,
then the feasible-action set
\[
    \mathcal A_{C_t}
    =
    \prod_{i=1}^N
    \left\{
        q^i\in\R_+^M:c_i^\top q^i\leq C_t^i
    \right\}
\]
determines the constraints on production quantities. Thus feasible production is constrained directly by the current system state $C_t=(C_t^1,\ldots,C_t^N)$. Additionally, suppose that capacities evolve according to
\[
    C_{t+1}^i
    =C_t^i-\xi_{it}^{\top}q_t^i,
    \qquad i\in[N],
\]
where $\xi_{it}\in\R_+^M$ represents production-induced capacity depletion during period $t$. The endogenous state dynamics are therefore affine, while the feasible-action set is linearly constrained by the endogenous state.

Let $g_i(E_t)\in\R^M$ denote the vector of unit profit margins at Facility~$i$, as determined by exogenous market and operating factors represented by $E_t$, such as product prices, input costs, and production conditions. For example, suppose that $E_t\in\Omega\subseteq\R^d$ and that
$g_i(e)=\alpha_i+D_i e$ for every facility $i\in[N]$, where $\alpha_i\in\R^M$ and $D_i\in\R^{M\times d}$ are known coefficients. The one-period reward is then $R_t=\sum_{i=1}^N g_i(E_t)^\top q_t^i$. \hfill $\Box$
\end{example}

\subsection{Distributional ambiguity and policies for the controller and adversary}
\label{sec:uncertainty-set}
A key feature of the distributionally robust framework is that the probability distributions governing the disturbances $\{W_t\}_{t\ge 0}$, which drive the system dynamics in \eqref{eq:affine_mdp_states}, are not assumed to be known precisely. Instead, they are allowed to vary within a family of probability distributions chosen adversarially by a fictitious adversary (nature). Following \cite{SHAPIRO_LI_ORL,LI_SHAPIRO_MP}, we cast the resulting problem as a dynamic game between the controller and the adversary, with the goal of identifying control policies that are robustly effective against all admissible distributions.



 \subsubsection{Markovian policies for the adversary.}    At each time $t \ge 0$, the adversary selects a joint probability distribution for $(W_t,U_t)$ according to a policy $\theta_t,$ depending on the present state $(S_t,E_t).$  In particular, given $S_t=s$, and $E_t=e$, an admissible Markovian policy selects a probability distribution $Q_t = \theta_t(\mathrm{d}w,\mathrm{d}u\mid s,e)$ from a distributional ambiguity set $\mathcal{Q}(e),$  independent of the history $\mathcal{H}_{t-1}.$ As clarified in Section~\ref{sec:FH-model}, once the deterministic controller policy is fixed, the adversary can infer the corresponding action from $(s,e)$. Here  $\{\mathcal{Q}(e)\}_{e \in \Omega}$ is a collection of  distributional ambiguity sets which characterize the DRO model. We begin with the moment-based distributional ambiguity sets specified in Assumption~\ref{assume:ambiguity-set} below; Section~\ref{sec:beyond-moments} later considers Wasserstein and Kullback--Leibler specifications.

 \begin{assumption}[Moment-based ambiguity sets]
     \label{assume:ambiguity-set}
     For every $e\in\Omega$,
     \begin{equation}
         \mathcal{Q}(e) = \big\{ Q \in \mathcal{P}(\W \times [0,1]): \E_Q\left[ G(W,e)  \right] = b(e), \ Q(U\leq u)=u \ \forall u\in[0,1] \big\}, 
         \label{eq:mom-ambiguity-set}
     \end{equation}
     where the moment function $G:\mathbb{W}\times\Omega\rightarrow\R^\ell$  and $b:\Omega\rightarrow\R^\ell$ satisfy one of the following sets of feasibility and regularity conditions.
     \begin{itemize}
         \item[(a)] \textit{Finite $\Omega$.} The state space $\Omega$ is finite, the function $G(\cdot,e)$ is continuous on $\mathbb{W}$, and $b(e)\in\operatorname{conv}\{G(w,e):w\in\W\}$ for every $e\in\Omega$.
        \item[(b)] \textit{Infinite $\Omega$.} The state space $\Omega$ is a
compact metric space, the function $G$ is jointly continuous on
$\W\times\Omega$, and $b$ is continuous. Additionally, there exists $\rho>0$ such that $B_\rho(b(e))\subseteq\operatorname{conv}\{G(w,e):w\in\W\}$ for every $e\in\Omega$.
     \end{itemize}
 \end{assumption}

The moment restrictions in \eqref{eq:mom-ambiguity-set} are understood to
be stated in an irredundant form: restrictions already implied by the
support $\W$ or by the other retained moment restrictions are omitted.
For example, a deterministic coefficient $W^s_{ij}=1$ is encoded directly
in $\W$; its redundant moment restrictions $\E_Q [W_{ij}] = 1, \E_Q [W_{ij}^2] = 1$ are omitted and do not enter the
interiority requirement in Assumption~\ref{assume:ambiguity-set}(b). Thus the assumption does not require every coefficient of $W$ to be random. 
Requiring one of Conditions (a) or (b) to hold in Assumption \ref{assume:ambiguity-set} above ensures the following regularity of the distributional ambiguity specification. 

\begin{lemma}[Regularity of the ambiguity sets]
\label{lem:ambiguity-set-regularity}
Suppose Assumption~\ref{assume:ambiguity-set} holds.
Then $\mathcal Q(e)$ is nonempty and weakly compact
for every $e\in\Omega$, and the correspondence
$e\mapsto\mathcal Q(e)$ is continuous when
$\mathcal P(\W\times[0,1])$ is equipped with the weak topology.
\end{lemma}

A proof of Lemma \ref{lem:ambiguity-set-regularity} is presented in Appendix \ref{sec:appendix-regularity}. Note that, in \eqref{eq:mom-ambiguity-set}, we have allowed the ambiguity set  to vary with $e\in\Omega$ in order to allow the collection of plausible one-period distributions for $W_t$ to be modulated by the observed exogenous state $E_t$. Such dependence is unnecessary when this collection does not vary with the exogenous context, as in the conventional i.i.d.\ benchmark. In that case, a common ambiguity set $\mathcal{Q}(e)=\mathcal{Q}$ for every $e\in\Omega$ is natural. Likewise, in settings where the exogenous process is absent or constant, the auxiliary uniform random variable $U$ and its marginal constraint in \eqref{eq:mom-ambiguity-set} may also be omitted.

The subscript $Q$ in \eqref{eq:mom-ambiguity-set} indicates that the pair $(W,U)$ is distributed on $\W\times[0,1]$ according to a given $Q \in\mathcal{Q}(e)$. Recall from Section~\ref{sec:notation} that $\W$ contains the possible realizations of $\{W_t\}_{t\geq0}$. The marginal constraint,
    $Q(U\leq u)=u
    \ \forall u\in[0,1],$
specifies a uniform distribution for $U$. It ensures that the exogenous transition follows the dynamics $E_{t+1}=F(E_t,U_t)$ stipulated in Assumption~\ref{assume:cond-indep}(b), while allowing the adversary to choose arbitrary contemporaneous dependence between $W_t$ and $U_t$.

 \begin{example}[Mean-dispersion based distributional ambiguity]
    \label{eg:mv-support-amb-set}

    Suppose that the support of the coefficient matrix is of the form $\W = \{w \in \R^{n \times p}: l_{ij} \leq w_{ij} \leq u_{ij} \forall i,j\}$. Let
    \begin{align}
        \mathcal I
        :=\{(i,j)\in[n]\times[p]:l_{ij}<u_{ij}\}
        \label{eq:index-I}
    \end{align}
    index the coefficients for which the respective $W_{ij}$ is not deterministic and hence having nondegenerate support intervals.
    For a random variable $X$ with mean $\mu$, let $\E[d(X,\mu)]$ denote a measure of dispersion; common examples include $d(X,\mu) = (X-\mu)^2$ and $d(X,\mu) = |X-\mu|$, in which case $\E[d(X,\mu)]$ corresponds, respectively, to the variance and mean absolute deviation of $X$. Then
    \begin{align}
        \mathcal{Q}_{\mathrm{md}}(e) := &\big\{ Q \in \mathcal{P}(\W \times [0,1]): \E_Q [W_{ij}] = \mu_{ij}(e)
        \quad \forall(i,j)\in\mathcal I, \notag\\
        &\qquad\qquad \E_Q [d(W_{ij},\mu_{ij}(e))] = \delta_{ij}(e)
        \quad \forall(i,j)\in\mathcal I,  \label{eq:md-amb-set}\\
        &\qquad\qquad Q(U \leq u) = u \quad \forall u \in [0,1] \big\} \notag
    \end{align}
    defines a distributional ambiguity set imposing mean-dispersion constraints on each coefficient with a nondegenerate support interval. If $(i,j)\notin\mathcal I$, then $W_{ij}=l_{ij}=u_{ij}$ under every distribution supported on $\W$, and no corresponding moment restriction is needed. Mean-dispersion specifications constitute the common moment-based ambiguity models in DRO; see, eg., \cite{bertsimas2005optimal, delage2010distributionally, goh2010distributionally, wiesemann2014distributionally}. While checking the satisfaction of Assumption~\ref{assume:ambiguity-set}a  for general moment functions can be NP-hard (see, eg., \cite{Pitowsky1991CorrelationPT}), their verification can be explicitly done for the  mean-dispersion based ambiguity sets considered here. 

    This example fits Assumption~\ref{assume:ambiguity-set} with $G = \{G_{ij}^{(1)}, G_{ij}^{(2)} : (i,j)\in\mathcal I\}$, where $G_{ij}^{(1)}(w,e) = w_{ij}$ and $G_{ij}^{(2)}(w,e) = d(w_{ij},\mu_{ij}(e))$. Letting the corresponding right-hand side coefficients be $b = \{b_{ij}^{(1)}, b_{ij}^{(2)} : (i,j)\in\mathcal I\}$, we have $b_{ij}^{(1)}(e) = \mu_{ij}(e)$ and $b_{ij}^{(2)}(e) = \delta_{ij}(e)$. For the variance specification $d(x,\mu)=(x-\mu)^2$, the feasibility requirement on $b(\cdot)$ in Assumption \ref{assume:ambiguity-set}(a) is guaranteed by
    \begin{align*}
        l_{ij} \leq \mu_{ij}(e) \leq u_{ij},
        \qquad
        0 \leq \delta_{ij}(e) \leq
        [\mu_{ij}(e)-l_{ij}][u_{ij}-\mu_{ij}(e)],
    \end{align*}
    for all $(i,j)\in\mathcal I$ and $e \in \Omega.$
    For the mean-absolute-deviation specification $d(x,\mu)=|x-\mu|$, the latter condition changes to 
    \begin{align*}
        0 \leq \delta_{ij}(e) \leq
        \frac{2[\mu_{ij}(e)-l_{ij}][u_{ij}-\mu_{ij}(e)]}{u_{ij}-l_{ij}}.
    \end{align*}
Both upper bounds follow from the classical Edmundson-Madansky
inequality for convex functions; see
\cite[Section~2]{huang1977bounds}. Indeed in both cases, the upper bound is attained by the distribution supported
on $\{l_{ij},u_{ij}\}$ with mean $\mu_{ij}(e)$. 
\hfill $\Box$
\end{example}

\subsubsection{Markovian policies for the controller}
At each time $t\geq0$, the controller chooses the action
$a_t=\pi_t(S_t,E_t)$ according to a deterministic Markovian policy
$\pi_t$, which is a measurable mapping from the present state $(S_t,E_t)$
to an action. The policy is admissible if
$\pi_t(s,e)\in\mathcal A_{s,e}$ for every $(s,e)\in\R^n_+\times\Omega$.

\subsection{The finite-horizon formulation}
\label{sec:FH-model}
Suppose the controller operates over the finite horizon \sloppy{$\{0,1,\ldots,T-1\}$}. Let $\Pi$ denote the collection of admissible deterministic Markovian policies for the controller and $\Theta$ the collection of admissible Markovian policies for the adversary.

Given $\pi=\{\pi_t\}_{t=0}^{T-1}\in\Pi$ and $\theta=\{\theta_t\}_{t=0}^{T-1}\in\Theta$, the system evolves as follows. At each time $t\in\{0,1,\ldots,T-1\}$, the controller and nature act given $(S_t,E_t)$: the controller selects ${a_t=\pi_t(S_t,E_t)\in\mathcal{A}_{S_t,E_t}}$, while nature selects $Q_t=\theta_t(\cdot\mid S_t,E_t)\in\mathcal{Q}(E_t)$. In the formulation below, nature responds after the deterministic policy $\pi$ is fixed and can therefore infer $a_t$ from $(S_t,E_t)$. Conditional on the current state, action, and selected law, $(W_t,U_t)$ is sampled from $Q_t$, conditionally independently of the history $\mathcal H_{t-1}$. The controller receives the reward in \eqref{eq:affine_mdp_rewards}, and the state then evolves according to \eqref{eq:affine_mdp_states} and $E_{t+1}=F(E_t,U_t)$.
The initial state $(S_0,E_0)$ has a fixed distribution $P_0\in\mathcal{P}(\R^n_+\times\Omega)$ such that $\E_{P_0}\Vert S_0 \Vert < \infty.$


Let $\P^{\pi,\theta}$ denote the probability distribution induced by the policy pair $(\pi,\theta)$, and let $\E^{\pi,\theta}$ denote expectation under $\P^{\pi,\theta}$. The resulting distributionally robust control problem is
\begin{align}
    \sup_{\pi \in \Pi} \; \inf_{\theta \in \Theta} \;
    \E^{\pi,\theta}\!\left[ \sum_{t=0}^{T-1} \gamma^t R_t + \gamma^T R_T  \right],
   \label{DR-MDP-model}
\end{align}
where $R_T$ is the terminal reward and $\gamma \in (0,1]$ is a discount factor. Here the reward sequence $\{R_t\}_{t=0}^{T-1}$ satisfies \eqref{eq:affine_mdp_rewards}.
Aligned with \eqref{eq:affine_mdp_rewards},  the terminal reward $R_T$ is taken to be an affine function of the endogenous system state:
\begin{align}
    R_T = f_0(E_T)S_T + g_0(E_T),
    \label{eq:terminal-reward}
\end{align}
where $f_0: \Omega \rightarrow \mathbb{R}^{1 \times n}$ and $g_0: \Omega \rightarrow \mathbb{R}.$ The following additional regularity conditions help state the dynamic programming principle for this finite-horizon control model.

\begin{assumption}[Regularity of the exogenous dynamics and model coefficients]
\label{assume:context-regularity}
One of the following alternatives holds.
\begin{itemize}
    \item[(a)] \textit{Finite $\Omega$.} For every $e\in\Omega$, the mapping $u\mapsto F(e,u)$ is continuous at Lebesgue-almost every $u\in[0,1]$.
    \item[(b)] \textit{Infinite $\Omega$.} The mapping $F:\Omega\times[0,1]\to\Omega$, the reward coefficients $r^s,r^a,r^o,f_0,g_0$ in \eqref{eq:affine_mdp_rewards} and \eqref{eq:terminal-reward}, {and the mapping $e\mapsto c_e$ in \eqref{eq:action_set}} are continuous.
\end{itemize}
\end{assumption}

\begin{assumption}[State-space invariance and action feasibility]
\label{assume:state-action-regularity}
For every ${(s,e)\in\R^n_+\times\Omega}$, the action set ${\mathcal{A}_{s,e}}$ in \eqref{eq:action_set} is nonempty and bounded. In addition, the positive orthant is invariant under the system transition mapping \eqref{eq:affine_mdp_states}; that is,
\[
    w^s s+w^a a+w^o\in\R^n_+
    \qquad
    \forall w\in\W,\ (s,e)\in\R^n_+\times\Omega,\ a\in\mathcal{A}_{s,e}.
\]
\end{assumption}

\begin{eg}[Revisiting capacity-constrained production] In Example \ref{eg:prod-planning}, 
if the capacity depletion coefficients $\xi_{it}$ satisfy $\xi_{it} \leq c_i$ componentwise for every possible realization, then any feasible action satisfies $C_{t+1}^i\geq C_t^i-c_i^\top q_t^i\geq0$. Hence the positive orthant is invariant under the system dynamics even though the production variables have negative coefficients in the state transition.    
\end{eg}

\subsection{The Dynamic programming principle}
\label{sec:robust-bellman-properties}
\label{sec:RBE}
The dynamic programming principle (DPP), when applicable, enables the decision-maker to construct an optimal policy for the multi-period problem \eqref{DR-MDP-model} by solving a sequence of local one-period robust optimization problems. Consequently, identifying conditions under which the DPP holds has received considerable attention in the literature on robust MDPs and stochastic control; see the references in Section \ref{sec:literature-review}. 

To state the DPP for \eqref{DR-MDP-model} together with pertinent conditions, we begin with the following definition of the $\tau$-period robust optimal value of policy $\pi$. For a horizon of $\tau$ periods, policies in $\Pi$ and $\Theta$ are restricted and reindexed to stages $0,\ldots,\tau-1$. For any fixed $\tau \in \{1,2,\ldots,T\},$ define
\begin{align*}
 &v^\pi_{\tau}(s,e)
  := \inf_{\theta \in \Theta}\E^{\pi,\theta} \left[ \sum_{t=0}^{\tau-1} \gamma^t R_t + \gamma^\tau v_0(S_\tau, E_\tau) \mid (S_0,E_0) = (s,e)
 \right],
\end{align*}
where $v_0(s,e) := f_0(e)s + g_0(e)$ is the terminal reward. Then the $\tau$-period robust value function is
\begin{align}
v_\tau(s,e) := \sup_{\pi \in \Pi} \ v^\pi_{\tau}(s,e).
\label{eq:robust-value}
\end{align}
A policy $\pi^\ast$ is optimal with $\tau$ periods to go if $v^{\pi^\ast}_{\tau}(s,e)=v_{\tau}(s,e)$ for all $(s,e).$

\begin{definition}[Robust Bellman operator and continuation value]
Given a measurable function $v:\R^n_+\times\Omega\to\R,$   we introduce an operator $\T$ whose action on $v$ is given by, 
\begin{align}
    \T(v)(s,e)
    :=\sup_{a\in\mathcal A_{s,e}}
    \left\{r(s,e,a)+\gamma\HH(v)(s,e,a)\right\},
    \label{eq:r-Bellman-op}
\end{align}
where 
\begin{align}
    \HH(v)(s,e,a)
    :=\inf_{Q\in\mathcal Q(e)}
    \E_Q\!\left[v\big(W^ss+W^aa+W^o,F(e,U)\big)\right],
    \label{eq:robust-continuation-op}
\end{align}
 is the one-step \textit{robust continuation value} 
given any $a \in \mathcal{A}_{s,e}$ and  $(s,e)\in\R_+^n\times\Omega$. In line with this notation, we refer to $\T$ as the \textit{robust Bellman operator} for the given distributionally robust control problem.
\end{definition}

\begin{lemma}[Regularity of the robust Bellman operator]
\label{lem:robust-expectation-regularity}
Suppose that Assumptions~\ref{assume:ambiguity-set}--\ref{assume:state-action-regularity} hold. Then for every continuous function $v:\mathbb{R}_+^n\times\Omega\to\mathbb{R}$, 
\begin{itemize}
    \item[a)] the robust continuation
value $\mathbb{H}(v)$ is finite and continuous on
$\mathsf{D}
    :=
    \bigl\{
        (s,e,a):
        s\in\mathbb{R}_+^n,\;
        e\in\Omega,\;
        a\in\mathcal{A}_{s,e}
    \bigr\};$ and 
    \item[b)] $\mathbb{T}(v)$ is finite and continuous on
$\mathbb{R}_+^n\times\Omega$.
\end{itemize}
The infimum in \eqref{eq:robust-continuation-op} and the supremum in \eqref{eq:r-Bellman-op} are attained and admit measurable  minimizing and maximizing selections, respectively.
\end{lemma}

\noindent
Lemma \ref{lem:robust-expectation-regularity} provides the regularity needed to justify the subsequent dynamic programming recursion. A proof of Lemma~\ref{lem:robust-expectation-regularity} is provided in
Appendix~\ref{sec:appendix-regularity}. Equipped with this regularity, the following result, adapted from \cite[Proposition 2.1]{SHAPIRO_LI_ORL}, describes the DPP associated with \eqref{DR-MDP-model}. 

\begin{proposition}[Dynamic programming principle]
    Suppose that Assumptions~\ref{assume:cond-indep}--\ref{assume:state-action-regularity} hold.
    Then the robust value functions $\{v_\tau\}_{\tau = 0}^T$ are finite and continuous, and  satisfy
    \begin{align}
        v_\tau = \T\big(v_{\tau-1}\big) \quad \text{for } \tau \in [T],
        \label{eq:DPP}
    \end{align}
    where $v_0(s,e)=f_0(e)s+g_0(e)$. The supremum and infimum in the Bellman operator definition \eqref{eq:r-Bellman-op}-\eqref{eq:robust-continuation-op} are attained, and there exists an optimal controller policy within $\Pi$.
    \label{prop:DPP}
\end{proposition}

A proof of Proposition~\ref{prop:DPP} is provided in
Section~\ref{sec:proof-dpp}. Note that for formulations that constrain the adversary's policy sequence $\theta=(\theta_t)_{t\geq0}$ to be time homogeneous, establishing a dynamic programming principle typically relies on additional rectangularity across states or state--action pairs; see \cite{shapiro2016rectangular,LI_SHAPIRO_MP} for a detailed treatment. Our dynamic-game formulation, pursued along the lines of \cite{SHAPIRO_LI_ORL}, places no restriction linking the adversary's selections across time. Consequently, the dynamic programming principle does not require a separate rectangularity assumption.

\section{Optimality of Affine Policies in the Distributionally Robust Model}
\label{sec:affine-optimality}
This section identifies conditions under which affine policies are optimal for distributionally robust control problems with constrained action spaces. As one would expect, affine policies are unlikely to be optimal unless the distributional ambiguity set and the underlying control problem possess suitable structure. Example \ref{eg:DR-Counter-example} illustrates the failure of affine optimality even in a simple one-dimensional model satisfying our assumptions. 

\begin{example}[Failure of affine optimality]
\label{eg:DR-Counter-example}
Consider a $T$-period model with one endogenous state and two exogenous states, $\Omega=\{0,1\}$. Let the exogenous process evolve according to $E_{t+1}=F(E_t,U_t)$, where
    $F(0,u)=\mathbf 1\{u\leq\tfrac12\}$ and $
    F(1,u)=\mathbf 1\{u\leq p\},$
for some $p\in(0,1)$ with $p\neq1/2$. At state $(s,e)$, let the action $a\in\mathcal A_{s,e}=[0,s]$ denote the amount of the endogenous stock retained for the next period. The remaining amount $s-a$ is consumed during the current period, and the state evolves according to
\[
    S_{t+1}=X_ta_t+Y_t,
    \qquad (X_t,Y_t)\in[0,1]^2.
\]
Take $\gamma=1$, and let the running and terminal rewards be
\[
    r(s,e,a)=\frac32(1+e)s+(s-a),
    \qquad
    R_T=\frac32(1+E_T)S_T.
\]
Define the distributional ambiguity sets to be
\begin{align}
    \mathcal{Q}(e) = \Big\{Q \in \mathcal{P}([0,1]^3): \ &\E_Q[X] = \E_Q[Y] = 1/2, \notag \\
    &\E_Q[(X-1/2)^2]=\E_Q[(Y-1/2)^2]=1/16, \notag\\
    &\E_Q[XY]=1/4,\quad Q(U\leq u)=u\quad \forall u\in[0,1] \Big\}.
    \label{eq:eg-amb-set}
\end{align}

The terminal value is $v_0(s,e)=\frac32(1+e)s$. To evaluate its robust continuation value at $e=0$, let $Z=F(0,U)$ and introduce the centered variables $\bar X=X-1/2,
    \bar Y=Y-1/2,
    \bar Z=Z-1/2.$
Then the moment restrictions imply $\E_Q[\bar X]=\E_Q[\bar Y]=\E_Q[\bar Z]=0, \ 
    \E_Q[\bar X^2]=\E_Q[\bar Y^2]=\frac1{16}, \ 
    \E_Q[\bar X\bar Y]=0,$
and $\E_Q[\bar Z^2]=1/4$. Applying Cauchy--Schwarz inequality to the centered variables gives 
\[
\begin{aligned}
\HH(v_0)(s,0,a)
&=\frac32\inf_{Q\in\mathcal Q}
  \E_Q\!\left[(1+Z)(Xa+Y)\right] \\
&=\frac{9(a+1)}8+
  \frac32\inf_{Q\in\mathcal Q}
  \E_Q\!\left[\bar Z(a\bar X+\bar Y)\right] \\
&=\frac{9(a+1)}8-\frac3{16}\sqrt{a^2+1},
\end{aligned}
\]
where the bound is attainable by a distribution in $\mathcal Q$. See Appendix~\ref{sec:appendix-counterexample} for a complete verification of this assertion. 

Next, with one period remaining, the Bellman recursion at $e=0$ is consequently
\[
    v_1(s,0)
    =
    \frac32s+
    \sup_{0\leq a\leq s}
    \left\{
        s-a+\HH(v_0)(s,0,a)
    \right\}.
\]
Hence the unique optimal action and the resulting value function are $a^\ast(s,0) = \min\{s,2/\sqrt{5} \}$ and 
\[
    v_1(s,0)
    =
    \begin{cases}
        \displaystyle
        \frac32s+\HH(v_0)(s,0,s),
        &0\leq s\leq2/\sqrt5,\\[2mm]
        \displaystyle
        \frac52s-\frac2{\sqrt5}
        +\HH(v_0)\!\left(s,0,\frac2{\sqrt5}\right),
        &s>2/\sqrt5.
    \end{cases}
\]
Thus $\HH(v_0)(s,0,\cdot)$ is non-affine in the action, whereas
the resulting robust optimal value function $v_1(\cdot,0)$ and the unique
optimal action rule $a^\ast(\cdot,0)$ are non-affine in  system
state.\hfill $\Box$
\end{example}

The example suggests separating the analysis into two questions: when does the robust continuation operator preserve affinity, and when does optimization over the action space preserve the resulting affine structure? We address these two questions in turn in the remainder of this section.

\subsection{Column-wise decomposability of ambiguity $\mathcal Q$ ensures $\mathbb H$ is affinity-preserving}
Here we identify column-wise decomposability of the distributional ambiguity sets $\mathcal Q(\cdot)$  as the first structural requirement that is conducive for allowing optimal policies to be affine. For introducing this notion and its consequence, let $\vaff$ denote the collection of continuous functions $v:\R_+^n\times\Omega\to\R$ of the form $v(s,e)=f(e)s+g(e)$, where $f:\Omega\to\R^{1\times n}$ and $g:\Omega\to\R$ are continuous.

\begin{definition}[Column-wise decomposable moment functions]
\label{defn:decomp-moments}
Writing the moment function in \eqref{eq:mom-ambiguity-set} as
$G=(G_1,\ldots,G_\ell)$, we say that $G$ is \textit{column-wise
decomposable} if each component $G_i$ depends, as a function of $w$,
only on a single column of $w$. In other words, for every $i\in[\ell]$, there
exists a column index $j_i\in[n+m+1]$ such that $G_i(w,e)$ depends
on $w$ only through its $j_i$-th column $w_{\cdot j_i}$.
\end{definition}

Note that the mean-dispersion ambiguity set in
Example~\ref{eg:mv-support-amb-set} is column-wise decomposable because
each of its scalar moment functions depends on a single coefficient
$W_{ij}$. Column-wise decomposability nevertheless permits moment
constraints involving multiple entries from the same column, as the
following example illustrates.

\begin{example}[Ambiguity sets with cross-moment constraints]
\label{eg:mean-covar-constraints}
For any $j \in [p],$ let $\mathcal{I}_j = \{i \in [n]: l_{ij} < u_{ij}\}$ and $\mathcal E_j    \subseteq
    \{(i,k)\in \mathcal{I}_j \times \mathcal{I}_j:i\leq k\}$ be an index set.  
Consider the distributional ambiguity set 
    \begin{align}
    \mathcal Q_{\mathrm{cm}}(e)
    :=\bigg\{Q\in\mathcal P(\W\times[0,1]):
    &\ \E_Q[W_{ij}]=\mu_{ij}(e)
    && \forall i\in \mathcal{I}_j,\ j\in[p],\notag\\
    &\ \E_Q[W_{ij}W_{kj}]=C^j_{ik}(e)
    && \forall (i,k)\in\mathcal E_j, j \in [p] \label{eq:cm-amb-set}\\
    &\ Q(U\leq u)=u
    && \forall u\in[0,1] \qquad\qquad \bigg\}.\notag
    \end{align}
Here,
$\mu_{ij}:\Omega\to\R$, $i\in[n]$, $j\in[p]$, and
$C^j_{ik}:\Omega\to\R$ for $(i,k)\in\mathcal E_j$, $j\in[p]$,
denote prescribed moment functions. They are assumed to be  continuous when $\Omega$ is infinite. Note that every second-moment constraint in
$\mathcal Q_{\mathrm{cm}}(e)$ involves entries from a single column of
$W$. Hence $\mathcal Q_{\mathrm{cm}}(e)$ is column-wise decomposable  in the sense of   Definition~\ref{defn:decomp-moments}. We revisit the
feasibility and tractability of these DRO formulations for different
choices of $\mathcal E_j$ in Section~\ref{sec:tractable_cases}.
\hfill $\Box$
\end{example}

\begin{assumption}
\label{assume:rectangular-support}
The joint support $\W$ of the coefficient matrix $W$ is the nonempty
rectangular set
\[
    \W
    =
    \left\{
        w\in\R^{n\times p}:
        l_{ij}\leq w_{ij}\leq u_{ij}
        \quad
        \forall i\in[n],\ j\in[p]
    \right\}.
\]
Recall that degenerate intervals are permitted: if $l_{ij}=u_{ij}$,
then the corresponding coefficient $W_{ij}$ is deterministic.
\end{assumption}





\begin{theorem}[Affinity preservation by the robust continuation operator $\HH$]
\label{thm:affine-continuation}
Suppose  Assumptions \ref{assume:cond-indep}--\ref{assume:rectangular-support} are satisfied and  the moment function $G$ is column-wise decomposable. Then the map $\HH$ is affinity preserving within every action orthant: that is, for every $v\in\vaff$ and $e\in\Omega$, the mapping
$(s,a)\mapsto\HH(v)(s,e,a)$, restricted to feasible state--action
pairs whose action component lies in a fixed orthant of $\R^m$, is affine in $(s,a)$. 
\end{theorem}

Column-wise moment constraints and product support allow separately selected $(W_{\cdot j},U)$ marginals to be conditionally combined given $U$. This separates nature's problem across the columns of $W$. In turn,  given an  function of the form $v(s,e) = f(e)s + g(e)$ that is affine in $s,$ this allows the adversary's optimization, 
\begin{align*}
    \HH[v](s,e,a) = \inf_{Q \in \mathcal{Q}} \E_Q\left[ f(F(e,U))[W^s s + W^a a + W^o] + g(F(e,U))\right],
\end{align*}
which is a linear program, defined in terms of probability measures as variables and parameterized in $s,a,$ to assume optimal values that are linear in the parameter $s$ and parameter $a$ in every orthant.  As we shall see next in Section~\ref{sec:sharpness}, when
column-wise decomposability is absent, the robust continuation operator
need not preserve affinity. This failure can, in turn, preclude affine
optimal policies even in simple models. A proof of Theorem~\ref{thm:affine-continuation} is provided in Section~\ref{sec:proof-continuation-affinity}. 

\subsection{Affine closure of the robust Bellman operator $\T$}
Having established that the robust continuation operator $\HH$ is affinity preserving under column-wise decomposable ambiguity sets, we next ask what additional conditions ensure that the  robust Bellman operator $\T$ in \eqref{eq:r-Bellman-op} inherits this affine-preservation. 

\begin{definition}[Affine closure property of $\T$]
\label{defn:affine-closure}
The set $\vaff$ is \textit{closed under} the robust Bellman operator $\T$ if $\T(v)\in\vaff$ for every $v\in\vaff$. 
\end{definition}

In Theorem~\ref{thm:closure-Bellman-Operator}, we show that the decomposable action-space structure introduced by \cite{affinemdp} for non-robust control is sufficient, provided that all feasible-action sets lie in a common orthant.
After reversing the signs of action coordinates if necessary, we take this
common orthant to be $\R^m_+$ in the statement below.

\begin{theorem}[Affine closure of the robust Bellman operator]
\label{thm:closure-Bellman-Operator}
The set $\vaff$ is closed under $\T$ if the conditions of Theorem~\ref{thm:affine-continuation} hold and, for every $(s,e)\in\R^n_+\times\Omega$, the feasible-action set possesses the following decomposable structure:
\begin{align}
    \mathcal A_{s,e}
    =
    \mathcal A^1_{s_1,e}\times\cdots\times
    \mathcal A^n_{s_n,e}
    \subseteq\R^m_+,
    \label{eq:decomposable-action-space}
\end{align}
where $m_1+\cdots+m_n=m$ and, for every $i\in[n]$,
\begin{align}
    \mathcal A^i_{s_i,e}
    =
    \left\{
        x^i\in\R^{m_i}:
        B^i\!\left[x^i-x_0^i(e)\right]
        \leq
        d^i\!\left[s_i+c_0^i(e)\right]
    \right\}.
    \label{eq:decomposed-action-space}
\end{align}
Here $B^i\in\R^{r_i\times m_i}$ and $d^i\in\R^{r_i}$ are fixed coefficients, while $x_0^i:\Omega\to\R^{m_i}$ and $c_0^i:\Omega\to\R_+$ may depend on the exogenous state and are continuous when $\Omega$ is infinite.
\end{theorem}

A proof of Theorem~\ref{thm:closure-Bellman-Operator} is provided in
Section~\ref{sec:proof-affine-closure}. To see the action-space geometry underlying Theorem~\ref{thm:closure-Bellman-Operator}, fix $e\in\Omega$. Under the coordinate-wise decomposable action structure, each state coordinate
$s_i$ is associated with an action block $a^i\in\R^{m_i}$. The feasible
set for this block depends on $s_i$ but is independent of the remaining
state coordinates $\{s_j:j\neq i\}$. Moreover, the full feasible-action
set is the Cartesian product of these coordinate-specific blocks. For
each $i\in[n]$,
\[
    \mathcal A^i_{s_i,e}
    =
    x_0^i(e)+[s_i+c_0^i(e)]\mathcal X^i,
\]
where $\mathcal X^i
    :=
    \{z \in\R^{m_i}:B^iz \leq d^i\}$
is a fixed nonempty bounded polytope in $\R^{m_i}$. Thus, as $s_i$
varies, the feasible-action polytope neither changes shape nor rotates:
it is translated by $x_0^i(e)$ and dilated by a factor that is affine in
$s_i$.

We next explain how this geometry preserves affinity under Bellman
optimization. Fix $v\in\vaff$. Because all feasible actions lie in a
common orthant, the robust continuation term is described by a single
affine piece of $\HH(v)$ throughout the feasible region. Let $q^i(e)$
denote the row-vector coefficient of the action block $a^i$ in the
Bellman objective. Maximizing over this block yields
\[
    q^i(e)x_0^i(e)
    +[s_i+c_0^i(e)]\sigma_{\mathcal X^i}(q^i(e)),
\]
where
    $\sigma_{\mathcal X^i}(q)
    :=
    \max\{qz: z\in\mathcal X^i\}$ is the support function of $\mathcal X^i$. This expression is affine in
$s_i$. Finally, the Cartesian-product structure separates the
maximization across action blocks, and the resulting affine
contributions add to produce a function in $\vaff$.

\subsection{Deducing optimal policy and its affinity from the structural Properties}
\label{sec:finite-horizon-optimality}
Because the terminal value function is affine in the endogenous state and
the robust Bellman operator maps affine functions to affine functions, an
inductive argument shows that the $\tau$-period robust optimal value
function $v_\tau$ is affine for every $\tau\in[T]$. This result is stated
formally in Theorem~\ref{thm:worst_case_value_fn}. To characterize the
coefficients of these affine value functions, we first define the relevant
worst-case expectations in what follows.

For any measurable function
$f:\Omega\rightarrow\mathbb{R}^{1\times n}$ and $j\in[p]$, define
\begin{align}
    \mathcal{R}_j(f,e)
    &:=
    \inf_{Q\in\mathcal{Q}(e)}
    \E_Q\!\left[f(F(e,U))W_{\cdot j}\right].
    \label{eq:DRO-operator}
\end{align}
Here, as before, $W_{\cdot j}$ denotes the $j$th column of the coefficient
matrix $W$, and the subscript $Q$ indicates that $(W,U)$ has joint
distribution $Q\in\mathcal{Q}(e)$. Thus the first $n$ operators $\mathcal R_1,\ldots,\mathcal R_n$ are defined in terms of
the state coefficients $W^s_{\cdot j}$, the next $m$ are defined in terms of the action columns $W^a_{\cdot j}$ , and the final operator $\mathcal R_{p}$ is defined in terms of the intercept $W^o$. 

For an action space satisfying the decomposable structure in
Theorem~\ref{thm:closure-Bellman-Operator}, partition $r^a(e)$ conformably
with the action blocks. For this purpose, let
\[
    M_0:=0,
    \qquad
    M_i:=\sum_{k=1}^i m_k,
    \quad i\in[n],
\]
where $m_i$ is the dimension of the action block corresponding to the state
coordinate $s_i$. Then $r^{a_i}(e)\in\R^{1\times m_i}$ consists of entries
$M_{i-1}+1,\ldots,M_i$ of $r^a(e)$ and contains the reward coefficients
associated with the $i$th action block. Likewise, define
\begin{align*}
    \mathcal{R}^{a_i}(f,e)
    &:=
    \left[
        \mathcal{R}_{n+j}(f,e):
        M_{i-1}<j\leq M_i
    \right]
    \in\R^{1\times m_i},
\end{align*}
which collects the robust continuation coefficients associated with that
action block. With this notation, define for every $\tau\in[T]$ and $i\in[n]$, 
\begin{align*}
    q_\tau^i(e)
    &:=
    r^{a_i}(e)
    +\gamma\mathcal{R}^{a_i}(f_{\tau-1},e), \text{ and }\\
    \kappa_\tau^i(e)
    &:=
    \max_{z\in\R^{m_i}}
    \left\{
        q_\tau^i(e)z:
        B^iz\leq d^i
    \right\}.
\end{align*}
The linear program defining $\kappa_\tau^i(e)$ is low-dimensional, being defined only with $m_i$-dimensional variables, and
depends on $(\tau,e)$ only through its objective coefficients.

\begin{theorem}[Affine optimal value functions]
\label{thm:worst_case_value_fn}
Suppose the conditions of
Theorem~\ref{thm:closure-Bellman-Operator} hold. Then, for every
$\tau\in[T]$,
\begin{align}
    v_\tau(s,e)
    &=
    f_\tau(e)s+g_\tau(e),
    \qquad
    (s,e)\in\mathbb{R}^n_+\times\Omega,
    \label{eq:affine-optimal-policy-value}
\end{align}
where the affine coefficients $f_\tau(e)\in\mathbb{R}^{1\times n}$ and $g_\tau(e)\in\mathbb{R}$ satisfy
\begin{align}
    \big[f_\tau(e)\big]_i
    &=
    r_i^s(e)
    +\gamma\mathcal{R}_i(f_{\tau-1},e)
    +\kappa_\tau^i(e),
    \qquad i\in[n],
    \label{eq:affine-f-recursion}\\
    g_\tau(e)
    &=
    r^o(e)
    +\gamma\E\!\left[g_{\tau-1}(F(e,U))\right]
    +\gamma\mathcal{R}_p(f_{\tau-1},e) +
    \sum_{i=1}^n
    \left[
        q_\tau^i(e)x_0^i(e)
        +c_0^i(e)\kappa_\tau^i(e)
    \right].
    \label{eq:affine-g-recursion}
\end{align}
Here, the expectation is taken with respect to
$U\sim\operatorname{Unif}[0,1]$.
\end{theorem}

Besides establishing the existence of an optimal policy that is affine,  Theorem \ref{thm:worst_case_value_fn}, together with Corollary~\ref{cor:affine-optimal-policy} below,  pin down the lower-dimensional recursions needed for evaluating its coefficients $\{f_\tau(\cdot), g_\tau(\cdot)\}_{\tau = 0}^T$.   Proofs of Theorem~\ref{thm:worst_case_value_fn} and Corollary~\ref{cor:affine-optimal-policy} are provided in Section~\ref{sec:proof-affine-optimality}.

\begin{corollary}[Optimality of affine policies]
\label{cor:affine-optimal-policy}
Under the conditions of
Theorem~\ref{thm:worst_case_value_fn}, for every $\tau\in[T]$ and
$i\in[n]$, there exists a measurable selection
\[
    z_\tau^{i,*}(e)
    \in
    \operatorname*{arg\,max}_{z\in\R^{m_i}}
    \left\{
        q_\tau^i(e)z:
        B^iz\leq d^i
    \right\}.
\]
An optimal action with $\tau$ periods remaining is given blockwise by
\[
    a_\tau^{i,*}(s,e)
    =
    x_0^i(e)
    +[s_i+c_0^i(e)]z_\tau^{i,*}(e),
    \qquad i\in[n].
\]
Consequently, the finite-horizon distributionally robust control problem
admits an optimal deterministic Markov policy that is affine in the
endogenous state.
\end{corollary}

\subsection{Sharpness of the column-wise decomposable ambiguity sets  requirement}
\label{sec:sharpness}

We next characterize the sharpness and limitations of the requirement that the distributional ambiguity sets $\mathcal{Q}(\cdot)$ be column-wise decomposable, which has been a key requirement underlying 
Theorems~\ref{thm:affine-continuation}-\ref{thm:worst_case_value_fn}.

\begin{proposition}[A sharp criterion for affinity preservation by $\HH$]
\label{prop:common-worst-law}
Suppose Assumptions~\ref{assume:ambiguity-set} and
\ref{assume:context-regularity} hold. For any fixed continuous function
$f:\Omega\rightarrow\R^{1\times n}$ and $e\in\Omega$, the worst-case expectation
$\Phi(z)    :=
    \inf_{Q\in\mathcal Q(e)}
    \E_Q\!\left[f(F(e,U))Wz\right],$
agrees on $\R_+^p$ with a linear function if and only if there exists a law
$Q^\ast\in\mathcal Q(e)$ that simultaneously attains all column-wise
minima; that is,
\begin{align}
    \E_{Q^\ast}\!\left[f(F(e,U))W_{\cdot j}\right]
    =
    \mathcal R_j(f,e),
    \qquad j\in[p].
    \label{eq:columnwise-DRO-obj}
\end{align}
In this case,
    $\Phi(z)
    =
    \sum_{j=1}^p z_j\mathcal R_j(f,e),    $ for $ z\in\R_+^p.$
\end{proposition}

Proposition~\ref{prop:common-worst-law} stipulates that for every continuous \(f\) and every \(e\), there must exist
a single distribution $Q^\ast$ that is simultaneously worst for all columns. This distribution may depend on \((f,e)\), but once \((f,e)\) is fixed, it may not depend on the coefficient \(z\). Column-wise moment constraints and product support guarantee such a joint distribution through the conditional-gluing argument in Theorem~\ref{thm:affine-continuation}. On the other hand, the presence of cross-column moment constraints can destroy this property, as we demonstrate next by revisiting Example~\ref{eg:DR-Counter-example} and varying its cross moment over the entire feasible range. A proof of Proposition~\ref{prop:common-worst-law} is provided in
Appendix~\ref{sec:proof-common-worst-law}.

\begin{eg}[Cross-moment sharpness in Example~\ref{eg:DR-Counter-example}]
\label{eg:cross-moment-extension}
We revisit Example~\ref{eg:DR-Counter-example}, replacing its cross-column restriction in \eqref{eq:eg-amb-set} by \(\E_Q[XY]=c\) and denoting the resulting ambiguity set by \(\mathcal Q_c\). Because \(X\) and \(Y\) have mean \(1/2\) and variance \(1/16\), Cauchy--Schwarz gives the necessary bounds \(c\in[3/16,5/16]\); the construction below shows that every value in this interval is feasible.

Since positive scaling does not affect the minimizing distributions, fix $f(e)=1+e$, the present state $e=0$, and consider any $c\in[3/16,5/16)$. Let \(Z=F(0,U)\) and take the centered variables \(\bar X=X-1/2\), \(\bar Y=Y-1/2\), and \(\bar Z=Z-1/2\). Once again, by the Cauchy--Schwarz inequality, the DRO objective pertaining to the action column in the left-hand side of \eqref{eq:columnwise-DRO-obj} is solved as follows:
\begin{align*}
    \inf_{Q\in\mathcal Q_c}\E_Q[f(F(0,U))W^a]
    &=
    \inf_{Q\in\mathcal Q_c}\E_Q[(1+Z)X] \\
    &=
    \frac34+\inf_{Q\in\mathcal Q_c}\E_Q[\bar Z\bar X]
    =
    \frac34-\sqrt{\frac14\cdot\frac1{16}}
    =
    \frac58.
\end{align*}
Here the Cauchy--Schwarz bound is attainable by a distribution
$Q\in\mathcal Q_c$ under which $\bar X=-\bar Z/2$ almost surely and
$\bar Y=\xi\bar X$, where $\xi$ is independent of $(X,Z)$ and takes the
values $+1$ and $-1$ with probabilities
$\lambda=(16c-3)/2$ and $1-\lambda$, respectively. Indeed,
$\E_Q[XY]=1/4+\E[\xi]\E[\bar X^2]
=1/4+(2\lambda-1)/16=c$. Further, any distribution \(Q\) attaining the above Cauchy--Schwarz bound must satisfy \(\bar X=-\bar Z/2\), or equivalently \(X=3/4-Z/2\), almost surely. Following the same argument, we also have
\begin{align*}
    \inf_{Q\in\mathcal Q_c}\E_Q[f(F(0,U))W^o]
    &=
    \inf_{Q\in\mathcal Q_c}\E_Q[(1+Z)Y]
    =
    \frac58,
\end{align*}
with any distribution \(Q\) attaining the above worst-case expectation satisfying \(Y=3/4-Z/2\) almost surely.

We next ask whether a single distribution $Q\in\mathcal Q_c$ can attain
both column-wise minima. Any such distribution must satisfy
$X=Y=3/4-Z/2$ almost surely and therefore
\[
    \E_Q[XY]
    =
    \E_Q\left[\left(\frac34-\frac Z2\right)^2\right]
    =
    \frac5{16} \neq c,
\]
unless $c = 5/16.$
Thus no common worst-case law exists for \(c\in[3/16,5/16)\), and consequently the robust continuation value is not linear in the nonnegative column weights. 

Having demonstrated this failure, we conclude the example by noting how it impacts the optimal policy structure.  Repeating the Bellman calculation in Example~\ref{eg:DR-Counter-example} yields the optimal action $a_c^\ast(s,0)= \min\{s, [
            4-16c  +\frac{2}{\sqrt5}\sqrt{1-(4-16c)^2} ]_+\};$  
see Appendix~\ref{sec:appendix-counterexample} for a complete verification. 
Hence the optimal policy is non-affine in $s$ for
$c\in[9/48,14/48)$, whereas $a_c^\ast(s,0)=0$ for
$c\in[14/48,15/48]$.
\hfill \(\Box\)
\end{eg}

Thus Proposition \ref{prop:common-worst-law} and the above example show that column-wise decomposability cannot in general be dropped without losing the affine-preservation and affine-optimality conclusions.

\section{Dual reformulations for solving optimal policy recursions} 
\label{sec:tractable_cases}
The affine recursions in Theorem~\ref{thm:worst_case_value_fn} require the evaluation of the column operators $\mathcal R_j(f,e)$ in \eqref{eq:DRO-operator}. To evaluate these operators, we first isolate a generic single-column problem and derive a general dual representation in Theorem~\ref{thm:dual}; we then identify moment specifications for which the representation reduces to a linear or semidefinite program. In the generic formulation, $Y$ represents a column $W_{\cdot j}$ of the coefficient matrix, while $E$ represents the next exogenous state $F(e,U)$. Thus, evaluating \eqref{eq:DRO-operator} requires solving DRO problems of the form
\begin{align}
    \inf_{Q \in \mathcal{Q}}  \E_Q \left[ \varphi(E)^\top Y\right],
    \label{eq:marg-mom-dro}
\end{align}
where  $\mathcal{Q}$ is a moment-marginal distributional ambiguity set of the form 
\begin{equation}
    \mathcal Q
    :=\left\{Q\in\mathcal P(\Omega \times\mathcal Y):
    \  \E_Q[G(Y)]=b, \  \operatorname{Law}_Q(E)=\nu\right\}.
    \label{eq:marginal-moment-set}
\end{equation}
In \eqref{eq:marginal-moment-set}, $E$ takes values in $\Omega$, which may be finite or a compact metric space, and $Y$ takes values in a compact set $\mathcal{Y} \subset \R^n.$ The distribution $\nu$ is a given marginal distribution on $\Omega$, while $\varphi:\Omega \to \R^n$, $G:\mathcal Y\to\R^\ell$, and $b\in\R^\ell$. This formulation is closely related to moment-constrained optimal transport; see, e.g., \cite{lecorre2026moment}.

In Proposition \ref{prop:marginal-moment-specialization}, we first show that each worst-case expectation operator $\mathcal R_j(f,e)$ in \eqref{eq:DRO-operator} can be written in the form \eqref{eq:marg-mom-dro}. For each
$j\in[p]$, let $I_j\subseteq[\ell]$ index the components of the moment
function in \eqref{eq:mom-ambiguity-set} that depend on the $j$-th column alone,  put $\ell_j:=|I_j|$, and write $G_j:\W_j\times\Omega\to\R^{\ell_j}$ and
$b_j:\Omega\to\R^{\ell_j}$ for the corresponding subvectors. Recall that 
$\W_j:=\prod_{i=1}^n[l_{ij},u_{ij}]$.

\begin{proposition}[Reduction of the operator $\mathcal R_j(f,e)$ to the marginal-moment DRO~\eqref{eq:marg-mom-dro}]
\label{prop:marginal-moment-specialization}
Suppose Assumptions~\ref{assume:ambiguity-set} and
\ref{assume:rectangular-support} hold and the moment function in
Assumption~\ref{assume:ambiguity-set} is column-wise decomposable into functions $\{G_j\}_{j =1}^{p}$, where $G_j: \W_j \times \Omega \rightarrow \R^{\ell_j}$. Given any continuous $f: \Omega \rightarrow \R^{1 \times n},$
$e \in \Omega,$ and $j \in [p],$ take $\mathcal Y=\W_j$ and make the following assignments in
\eqref{eq:marg-mom-dro}--\eqref{eq:marginal-moment-set} for the computation
of $\mathcal{R}_j(f,e)$ in \eqref{eq:DRO-operator}:
\begin{align*}
    \varphi(x) = f(x)^\top, \quad \ell=\ell_j, \quad G = G_j(\cdot,e), \quad  b = b_j(e), \text{ and } \quad  \nu = \operatorname{Law}(F(e,U)),
\end{align*}
where $U$ is $\textnormal{Unif}[0,1]$. Then
\begin{align}
\mathcal R_j(f,e)
&=\inf_{Q\in\mathcal Q}\E_Q[\varphi(E)^\top Y].
\label{eq:column-marginal-moment-dual}
\end{align}
\end{proposition}

A proof of Proposition~\ref{prop:marginal-moment-specialization} is
provided in Appendix \ref{sec:appendix-tractability}. The remainder of this section uses this generic notation for making the results useful beyond this immediate control context. Section~\ref{sec:beyond-moments} returns to the control-model notation established in previous sections.

\begin{theorem}[Marginal--moment duality]
\label{thm:dual}
Suppose that $\varphi$ and $G$ are continuous and the ambiguity set
$\mathcal Q$ in \eqref{eq:marginal-moment-set} is nonempty. Then
\begin{equation}
\inf_{Q\in\mathcal Q}\E_Q[\varphi(E)^\top Y]
=\sup_{\alpha\in\R^\ell}
\left\{\alpha^\top b
+\E_{\nu} \left[\min_{y\in\mathcal Y}
\left\{\varphi(E)^\top y-\alpha^\top G(y)\right\}\right]\right\}.
\label{eq:general-moment-dual}
\end{equation}
If $b$ lies in the relative interior of
$\operatorname{conv}\{G(y):y\in\mathcal Y\}$, the supremum is attained.
\end{theorem}

The proof of Theorem~\ref{thm:dual} is provided in
Appendix~\ref{sec:appendix-tractability}. In Theorem~\ref{thm:dual}, note
that all functions defined on $\Omega$ are automatically continuous when
$\Omega$ is finite. The theorem is a specialization of classical duality
for generalized moment problems; see
\cite{balder1987duality,shapiro2001duality}.

For the rest of this section, we identify compact LP or SDP reformulations of \eqref{eq:general-moment-dual} under affine, mean-dispersion, and cross-moment specifications, assuming throughout that $\Omega$ is finite and $Y$ has a rectangular support $\mathcal Y=\prod_{i=1}^n[l_i,u_i]$. With $\Omega$ being finite in this case, write $\nu_x = \P(E=x)$ as the probability mass function corresponding to $\nu.$ In the computation of $\mathcal{R}_j(f,e)$ detailed in Proposition \ref{prop:marginal-moment-specialization}, this automatically means
\begin{align*}
\nu_x = \P(F(e,U) = x)  \quad  \forall x \in \Omega.
\end{align*}


\subsection{DRO with mean-dispersion specifications}
\label{sec:dual-md}
Let $\mathcal I:=\{i\in[n]:l_i<u_i\}$ index the nondegenerate coordinate intervals. Rather than deleting the remaining coordinates, we retain their contribution explicitly so that each reformulation below gives the value of
the original problem. Because $Y_i=l_i=u_i$ for $i\notin\mathcal I$, define
\[
    D(\varphi):=\sum_{i\notin\mathcal I}l_i
    \sum_{x\in\Omega}\nu_x[\varphi(x)]_i.
\]

\begin{proposition}[Mean-absolute-deviation ambiguity]
\label{prop:minEXY_mae}
Suppose that the nonredundant moment restrictions in the ambiguity set in \eqref{eq:marginal-moment-set} are $\E_Q[Y_i]=\mu_i$ and
$\E_Q|Y_i-\mu_i|=\delta_i$ for every $i\in\mathcal I$, where
$l_i < \mu_i < u_i$ and
$0\leq\delta_i\leq2(\mu_i-l_i)(u_i-\mu_i)/(u_i-l_i)$.
Then
\begin{align}
\inf_{Q\in\mathcal Q}\E_Q[\varphi(E)^\top Y]=
D(\varphi)+
\max_{\lambda,\alpha,\beta}\quad
&\sum_{i\in\mathcal I}
\left[\sum_{x\in\Omega}\nu_x\lambda_{ix}
+\alpha_i\mu_i+\beta_i\delta_i\right]
\notag\\
\textnormal{s.t.}\quad
&\lambda_{ix}\leq([\varphi(x)]_i-\alpha_i)l_i
-\beta_i(\mu_i-l_i),
&&i\in\mathcal I,\ x\in\Omega,\notag\\
&\lambda_{ix}\leq([\varphi(x)]_i-\alpha_i)\mu_i,
&&i\in\mathcal I,\ x\in\Omega,\notag\\
&\lambda_{ix}\leq 
([\varphi(x)]_i-\alpha_i)u_i-\beta_i(u_i-\mu_i),
&&i\in\mathcal I,\ x\in\Omega,
\label{eq:mad-lp}
\end{align}
where $\alpha_i,\beta_i,\lambda_{ix}\in\R$. Hence
the DRO objective is the value of an LP with
$|\mathcal I|[|\Omega|+2]$ variables and
$3|\mathcal I||\Omega|$ constraints.
\end{proposition}

A proof of Proposition~\ref{prop:minEXY_mae} is provided in
Appendix~\ref{sec:appendix-tractability}. The same argument produces an exact semidefinite formulation when the distributional ambiguity set $\mathcal Q$ is specified by mean--variance constraints.

\begin{proposition}[Mean--variance ambiguity]
\label{prop:minEXY_mv}
Suppose that the nonredundant moment restrictions in the ambiguity set in \eqref{eq:marginal-moment-set} are $\E_Q[Y_i]=\mu_i$ and
$\E_Q[(Y_i-\mu_i)^2]=\delta_i$ for every $i\in\mathcal I$, where
$l_i < \mu_i < u_i$ and
$0\leq\delta_i\leq(\mu_i-l_i)(u_i-\mu_i)$. Then
\begin{align}
\inf_{Q\in\mathcal Q}\E_Q[\varphi(E)^\top Y]
=\sup_{\lambda,\alpha,\beta,\tau}\quad
&D(\varphi)+\sum_{i\in\mathcal I}
\left[\sum_{x\in\Omega}\lambda_{ix}
+\alpha_i\mu_i+\beta_i\delta_i\right]
\notag\\
\textnormal{s.t.}\ 
&\begin{bmatrix}
-\lambda_{ix}-\nu_x\beta_i\mu_i^2+\tau_{ix}l_iu_i
&
\tfrac12 h_{ix}\\
\tfrac12 h_{ix}
&
-\nu_x\beta_i+\tau_{ix}
\end{bmatrix}\succeq0,
&&i\in\mathcal I,\ x\in\Omega,\notag\\
&\tau_{ix}\geq0,
&&i\in\mathcal I,\ x\in\Omega.
\label{eq:mean-variance-sdp}
\end{align}
where $\alpha_i,\beta_i,\lambda_{ix}\in\R$ and $h_{ix}$ denotes the
affine expression
$\nu_x([\varphi(x)]_i-\alpha_i+2\beta_i\mu_i)
-\tau_{ix}(l_i+u_i)$. This is a semidefinite
program with $O(|\mathcal I||\Omega|)$ variables and constraints.
\end{proposition}

Thus the computation separates into a $2\times2$ linear matrix inequality
for each uncertain coordinate and exogenous state. The proof of Proposition~\ref{prop:minEXY_mv} is provided in
Appendix~\ref{sec:appendix-tractability}.

\subsection{DRO with mean-variance and cross-moment specifications}
\label{sec:dual-cm}
Following Example \ref{eg:mean-covar-constraints},
we next allow the distributional ambiguity set $\mathcal{Q}$ to prescribe $\E_Q[Y_i]=\mu_i$, $i\in \mathcal I$, and
$\E_Q[Y_iY_k]=C_{ik}$ for $(i,k)$ in an index set
$\mathcal E\subseteq\{(i,k)\in \mathcal I \times \mathcal I :i\leq k\}.$ Moments involving coordinates outside
$\mathcal I$ are fixed by their deterministic values and are therefore
redundant. As above, their objective contribution is retained through
$D(\varphi)$.

Let $\mathcal Y_{\mathcal I}:=\prod_{i\in\mathcal I}[l_i,u_i]$. For treating this DRO model that includes cross-moment information, let $\mathcal M_2(\mathcal Y_{\mathcal I})$ denote the
smallest closed convex cone containing
$\binom{1}{y}\binom{1}{y}^{\!\top}$ for every $y\in\mathcal Y_{\mathcal I}$, and
write $\mu=(\mu_i)_{i\in\mathcal I}$.  Following \cite{natarajan2011mixed,natarajan2017reduced}, the resulting ambiguity set $\mathcal Q$ is nonempty if and only if there exists a symmetric matrix $M\in\mathbb S^{|\mathcal I|}$ such that
\begin{equation}
    \begin{pmatrix}
        1 & \mu^\top\\
        \mu & M
    \end{pmatrix}
    \in\mathcal M_2(\mathcal Y_{\mathcal I}),
    \qquad
    M_{ik}=C_{ik}
    \quad \forall(i,k)\in\mathcal E.
    \label{eq:cm-nonempty}
\end{equation}
In \eqref{eq:cm-nonempty}, the entries of $M$ not indexed by $\mathcal E$ are unrestricted and provide a completion of the partially specified second-moment matrix. Proposition
\ref{prop:complete-second-moment} below gives the exact 
finite-dimensional moment cone formulation for this instance.

\begin{proposition}[Mean--variance and cross-moment ambiguity]
\label{prop:complete-second-moment}
Suppose that the moment restrictions in
\eqref{eq:marginal-moment-set} are
$\E_Q[Y_i]=\mu_i$, $i\in\mathcal I$, and
$\E_Q[Y_iY_k]=C_{ik}$, $(i,k)\in\mathcal E$,
and that \eqref{eq:cm-nonempty} holds. Then
\begin{align}
\inf_{Q\in\mathcal Q}\E_Q[\varphi(E)^\top Y]
=D(\varphi)+
\min_{\{\Gamma_x\}_{x\in\Omega}}\quad
&\sum_{x\in\Omega}\sum_{i\in\mathcal I}
    \varphi_i(x)[\Gamma_x]_{0i}
\notag\\
\textnormal{s.t.}\quad
&\Gamma_x\in\mathcal M_2(\mathcal Y_{\mathcal I}),
&&x\in\Omega,
\notag\\
&[\Gamma_x]_{00}=\nu_x,
&&x\in\Omega,
\notag\\
&\sum_{x\in\Omega}[\Gamma_x]_{0i}=\mu_i,
&&i\in\mathcal I,
\notag\\
&\sum_{x\in\Omega}[\Gamma_x]_{ik}=C_{ik},
&&(i,k)\in\mathcal E,
\label{eq:mean-crossmoment-conic}
\end{align}
where each $\Gamma_x\in\mathbb S^{1+|\mathcal I|}$
has rows and columns indexed by $\{0\}\cup\mathcal I$.
\end{proposition}


A proof of Proposition~\ref{prop:complete-second-moment} is provided in Appendix~\ref{sec:appendix-tractability}. Under the control-model specialization in Proposition~\ref{prop:marginal-moment-specialization}, $Y=W_{\cdot j}$. Thus, the moments specified above couple entries within a single column of $W$, rather than entries from different columns. They therefore preserve column-wise decomposability and are distinct from the cross-column moment restrictions in the counterexample in Section~\ref{sec:sharpness}, which destroys affinity preservation.

The moment-cone condition in \eqref{eq:cm-nonempty} gives an
exact finite-dimensional characterization of nonemptiness, although the
resulting cone need not admit a tractable description.  As we show in
Theorem~\ref{thm:overlap_sdptheorem} below, cross-moment
specifications become tractable when their sparsity separates the rows into low-dimensional blocks.

\begin{theorem}[Block-separable second moments]
\label{thm:overlap_sdptheorem}
For the cross-moment ambiguity set in
Proposition~\ref{prop:complete-second-moment}, suppose also that $\mathcal I$ can be partitioned into blocks of size at most two such that the indices in every pair $(i,k)\in\mathcal E$ belong to the same block. Then the DRO objective
admits an exact semidefinite-program formulation whose size is polynomial
in $n$, $|\Omega|$, and $|\mathcal E|$.
\end{theorem}

\noindent 
An explicit SDP formulation is given in
\eqref{eq:block-second-moment-sdp} in the proof of Theorem \ref{thm:overlap_sdptheorem} in  Appendix~\ref{sec:proof-block-second-moments}.
Such use of cross-moment specifications sparsely to derive tractable formulations have been of independent interest, see eg., \cite{padmanabhan2021exploiting,liu2026lifting}.

\section{Beyond moment-based ambiguity sets}
\label{sec:beyond-moments}
Thus far, our analysis of affine optimality has focused on moment-based distributional ambiguity sets, for which the column-wise decomposability condition in Definition~\ref{defn:decomp-moments} provides a transparent
primitive condition for affinity preservation. The criterion in
Proposition~\ref{prop:common-worst-law}, however, is not intrinsically moment-based; the moment assumptions in its statement supply the compactness, continuity, and attainment needed for its application. Likewise, the conditional-gluing
argument in the proof of Theorem~\ref{thm:affine-continuation} depends on column-wise structure rather than on the particular form of the restrictions. We therefore extend the analysis in this section to other commonly used distributional ambiguity sets.

Recall that $p=n+m+1$ and
$\W_j=\prod_{i=1}^n[l_{ij},u_{ij}]$ denotes the support of the $j$th
column $W_{\cdot j}$. Thus Assumption~\ref{assume:rectangular-support}
says that a matrix $w\in\R^{n\times p}$ belongs to $\W$ exactly when
$w_{\cdot j}\in\W_j$ for every $j\in[p]$. We write
$\operatorname{Law}_Q(X)$ for the distribution of a random variable $X$
under $Q$.

\begin{definition}[Column-wise marginal decomposability]
\label{def:column-marginal-decomposability}
We call an ambiguity set $\mathcal Q\subseteq\mathcal P(\W\times[0,1])$
\textit{column-wise marginally decomposable} if there exist nonempty
families $\mathcal Q_j\subseteq\mathcal P(\W_j)$, $j\in[p]$, such that
\begin{equation}
    \mathcal Q
    =\left\{Q\in\mathcal P(\W\times[0,1]):
        \operatorname{Law}_Q(W_{\cdot j})\in\mathcal Q_j
        \ \forall j\in[p],\ \operatorname{Law}_Q(U)=\operatorname{Unif}[0,1]
      \right\}.
    \label{eq:column-marginal-ambiguity}
\end{equation}
\end{definition}

Thus membership in $\mathcal Q$ is determined by the marginal distribution
of each column $W_{\cdot j}$ and the prescribed uniform marginal of $U$.
The adversary may nevertheless choose arbitrary dependence between $W$ and
$U$, as well as among the columns of $W$.

\begin{example}[Column-wise Wasserstein ambiguity]
\label{eg:Wass-DRO}
For every $j\in[p]$, let $Q_j^{\mathrm{ref}}\in\mathcal P(\W_j)$. Given
a radius $\delta_j\geq0$, consider the Wasserstein ball
\begin{equation}
    \mathcal Q_j^{\mathrm W}
    :=\left\{Q_j\in\mathcal P(\W_j):
       \mathsf W(Q_j,Q_j^{\mathrm{ref}})\leq\delta_j\right\},
    \label{eq:column-wasserstein-ambiguity}
\end{equation}
where for a fixed Wasserstein order $r \geq 1,$ the respective Wasserstein distance $\mathsf W(Q,Q')^r=\inf_{\pi\in\Pi(Q,Q')}
\int\lVert w-w'\rVert^r,\pi(\mathrm dw,\mathrm dw'),$ and
$\Pi(Q,Q')$ denotes the set of couplings of $Q$ and $Q'$. Using
$\{\mathcal Q_j^{\mathrm W}\}_{j=1}^p$ in
\eqref{eq:column-marginal-ambiguity} leaves the coupling between $W$ and
$U$ unrestricted. \hfill $\Box$
\end{example}

\begin{example}[Column-wise Kullback--Leibler ambiguity]
\label{eg:KL-DRO}
For $Q,Q'\in\mathcal P(\W_j)$, let
$D_{\mathrm{KL}}(Q\Vert Q'):=\int\log(\mathrm dQ/\mathrm dQ')\,\mathrm dQ$
when $Q\ll Q'$, and $D_{\mathrm{KL}}(Q\Vert Q'):=+\infty$ otherwise.
Given $Q_j^{\mathrm{ref}}\in\mathcal P(\W_j)$ and a radius
$\delta_j\geq0$, define
\begin{equation}
    \mathcal Q_j^{\mathrm{KL}}
    :=\left\{Q_j\in\mathcal P(\W_j):
       D_{\mathrm{KL}}(Q_j\Vert Q_j^{\mathrm{ref}})\leq\delta_j\right\}.
    \label{eq:column-kl-ambiguity}
\end{equation}
As in Example~\ref{eg:Wass-DRO}, using
$\{\mathcal Q_j^{\mathrm{KL}}\}_{j=1}^p$ in
\eqref{eq:column-marginal-ambiguity} leaves the coupling between $W$ and
$U$ unrestricted. Suitable $\phi$-divergence ambiguity sets can be treated
similarly. \hfill $\Box$
\end{example}

Returning to the control model, one may allow the marginal families to vary with the exogenous state and require $\mathcal Q(e)$ to be column-wise marginally decomposable for every $e\in\Omega$, with associated families $\mathcal Q_j(e)$. Thus the reference laws and radii in Examples~\ref{eg:Wass-DRO} and~\ref{eg:KL-DRO} may be replaced by
$Q_j^{\mathrm{ref}}(e)$ and $\delta_j(e)$ or $\delta_j(e)$. 
 For finite $\Omega,$ let 
\begin{align*}
    p_e(x) := \P( F(e,U) = x) \quad \text{ for all } e,x \in \Omega. 
\end{align*}

\begin{theorem}[Affinity preservation under column-wise marginal decomposability]
\label{thm:column-marginal-affinity}
Suppose $\Omega$ is finite, $F$ is measurable,
Assumption~\ref{assume:rectangular-support} holds,
and the state-space invariance condition in
Assumption~\ref{assume:state-action-regularity} holds.
If $\mathcal Q(e)$ is column-wise marginally decomposable
for every $e\in\Omega$, then the robust continuation
operator $\HH$ is affinity preserving in every action orthant. In particular, for every $v(s,e)=f(e)s+g(e)\in\vaff$
and every feasible $(s,e,a)$ with $a\in\R_+^m$,
\begin{align}
    \HH(v)(s,e,a)
    =
   \sum_{x\in\Omega}p_e(x)g(x)
    +\sum_{j=1}^n s_j\mathcal R_j(f,e)
    +\sum_{k=1}^m a_k\mathcal R_{n+k}(f,e)
    +\mathcal R_p(f,e).
    \label{eq:column-marginal-continuation}
\end{align}
\end{theorem}


A proof of Theorem~\ref{thm:column-marginal-affinity} is provided in Appendix~\ref{sec:proof-column-marginal-affinity}. Theorem~\ref{thm:column-marginal-affinity} is a structural result that serves as the counterpart of Theorem \ref{thm:affine-continuation} for DRO formulations that are not moment based. It does
not, by itself, verify the compactness and regularity conditions required for
the dynamic-programming principle. The Wasserstein
and Kullback--Leibler results below verify these conditions for their respective ambiguity sets and also provide explicit dual representations of the coefficient operators.

\subsection{Column-wise Wasserstein ambiguity}

\begin{theorem}[Affine optimality under column-wise Wasserstein ambiguity]
\label{thm:wasserstein-affine-optimality}
Suppose $\Omega$ is a finite set and the distributional ambiguity sets $\{\mathcal Q(e)\}_{e \in \Omega}$ satisfy the column-wise specification in \eqref{eq:column-marginal-ambiguity}, where $\mathcal Q_j(e)$ is given by the Wasserstein ball in Example~\ref{eg:Wass-DRO}, with the respective reference distribution  $Q_j^{\mathrm{ref}}(e)\in\mathcal P(\W_j),$ and radius
$\delta_j(e)>0$. Then, under Assumptions~\ref{assume:cond-indep},
\ref{assume:context-regularity}-\ref{assume:rectangular-support} and the decomposable action spaces in \eqref{eq:decomposable-action-space}-\eqref{eq:decomposed-action-space}, the optimal value functions satisfy the affine
coefficient recursions displayed in Theorem~\ref{thm:worst_case_value_fn}, with
$\mathcal R_j$ evaluated as
\begin{align*}
\mathcal R_j(f,e)
=\sup_{\substack{\rho\geq0,\\ \psi\in\R^{|\Omega|}}}
\left\{\sum_{x\in\Omega}p_e(x)\psi_x -\rho\delta_j(e)^r
+ \E_{Q_j^{\textnormal{ref}}(e)} \left[
\min_{\substack{x\in\Omega,\\ w \in\W_{j}}}
\left\{f(x)w+\rho\lVert w-W_{\cdot j}\rVert^r-\psi_x\right\}
\right]\right\}.
\end{align*}
Moreover, the affine policy specified in
Corollary~\ref{cor:affine-optimal-policy} is optimal.
\end{theorem}

The proof is provided in Appendix~\ref{sec:proof-wasserstein-affinity}.
Other transportation costs can be treated analogously by replacing the norm
in Example~\ref{eg:Wass-DRO}.

\subsection{Column-wise Kullback--Leibler ambiguity}

\begin{theorem}[Affine optimality under column-wise Kullback--Leibler ambiguity]
\label{thm:kl-affine-optimality}
Suppose $\Omega$ is a finite set and the distributional ambiguity sets $\{\mathcal Q(e)\}_{e \in \Omega}$ satisfy the column-wise specification in \eqref{eq:column-marginal-ambiguity}, where $\mathcal Q_j(e)$ is given by the Kullback-Liebler ball in Example~\ref{eg:KL-DRO}, with the respective reference distribution  $Q_j^{\mathrm{ref}}(e)\in\mathcal P(\W_j),$ and radius
$\delta_j(e)>0$. Then, under Assumptions~\ref{assume:cond-indep},
\ref{assume:context-regularity}-\ref{assume:rectangular-support} and the decomposable action spaces in \eqref{eq:decomposable-action-space}-\eqref{eq:decomposed-action-space}, the optimal value functions satisfy the affine
coefficient recursions in Theorem~\ref{thm:worst_case_value_fn}, with
$\mathcal R_j$ evaluated as
\begin{align*}
\mathcal R_j(f,e)
=\sup_{\substack{\rho>0,\\ \psi\in\R^{|\Omega|}}}
\Bigg\{\sum_{x\in\Omega}p_e(x)\psi_x-\rho\delta_j(e)
-\rho\log\E_{Q_j^{\textnormal{ref}}(e)} \left[
\exp\!\left(
-\frac{1}{\rho}\min_{x\in\Omega}\{f(x)W_{\cdot j}-\psi_x\}
\right) \right]\Bigg\}.
\end{align*}
Moreover, the affine policy specified in
Corollary~\ref{cor:affine-optimal-policy} is optimal.
\end{theorem}
\noindent 
A proof of Theorem \ref{thm:kl-affine-optimality} is provided in Appendix~\ref{sec:proof-kl-affinity}.

\section{Numerical Experiments}
\label{sec:simulation}
We examine the production planning model in Example \ref{eg:prod-planning} numerically, to study when robustness improves decisions learned from limited data, its protection against distribution shifts, and how affine policy optimality helps with computational scalability. For all experiments other than the scalability study, we consider $N=2$ facilities producing $M=3$ products each. In the model described in Example \ref{eg:prod-planning}, we set the capacity requirement $c_i$ per unit  of each product to one, the initial capacity of each facility to $C_0^i=100$, the planning horizon to $T=10$ periods, and the per-period discount factor to $\gamma=0.95$, with zero terminal reward.

The exogenous state $E_t=(D_t,L_t)$ records market regime $D_t$ and an operating stress factor $L_t$, each taking values in $\{0,\ldots,7\}$, giving 64 states in total. Its transitions are given by $E_{t+1} = \mathcal{R}(AE_t + b + \varepsilon_t),$ where $\mathcal{R}(\cdot)$ rounds each coordinate and clips it to $[0,7],$ the matrix $A = [1/2, -1/4; 1/4, 1/2],$ vector $b = [2.88, 1.25],$ and $\{\varepsilon_t\}_{t \geq 0}$ are 2-dimensional i.i.d. Gaussian vectors with zero mean, $E[\varepsilon_{t1}^2]=E[\varepsilon_{t2}^2]=4 $ and $E[\varepsilon_{t1}\varepsilon_{t2}] = 2.$ This exogenous chain is recurrent and is initiated at its stationary distribution. The capacity depletion coefficients $\xi_{ijt}$ in Example \ref{eg:prod-planning} are taken to be distributed as $\xi_{ijt}\mid E_t=e\sim\operatorname{Beta}\!\left(k\mu_{ij}(e),k(1-\mu_{ij}(e))\right),$ independent of $E_{t+1}$ and any other coefficient. Here $\mu_{ij}(d,\ell) = \bar{\mu}_{ij} [6+0.125d+0.25\ell]/7,$ where $\bar{\mu}_{1\,\cdot} = (0.2, 0.4, 0.7)$ and $\bar{\mu}_{2\,\cdot} = (1/4, 1/2, 3/4).$ In the experiments, we compare the cases $k = 1$ and $k = 3,$ the former corresponding to greater coefficient of variation. 

At the system's capacity state $s=(C^1,\ldots,C^N)$ and exogenous state $e=(d,\ell)$, the one-period reward from production quantities $q=(q_{ij}: i \leq N, j \leq M)$ is $r(s,e,q)=\sum_{i=1}^N\sum_{j=1}^M g_{ij}(e)q_{ij},$ where $g_{ij}(e)$ is the exogenous factor determining the profit margin. It is given by  $g_{ij}(d,\ell)=m(d) a_{ij}-b_{ij}\ell /7,$ with $a_{ij}$ denoting the baseline profit per unit for producing product $j$ at facility $i$,  $b_{ij}$ the respective operating-cost coefficient, the market factor $m(d) = 0.8+d/15$  under nominal market conditions $d \leq 6$, and $m(7) = 8$ under a premium market condition. For our synthetic experiments, we have fixed the baseline unit profits at $a_{1\,\cdot} = (1,1.5,2), a_{2\,\cdot} = (1, 1.5, 2.5),$ and operating cost coefficients $ b_{1\,\cdot} = (0.15, 0.25, 0.35),$ $b_{2\,\cdot} = (0.2, 0.2, 0.3).$ Capacity  $s$ restricts the feasible production quantities, as in
Eg.~\ref{eg:prod-planning}.

Given a history of $B$ consecutive transitions
$(E_t,E_{t+1},\{\xi_{it}\}_{i=1}^N)$, we use empirical conditional
averages to fit (i) the proposed DRO model with mean--absolute-deviation
ambiguity and (ii) the nominal stochastic control model using sample
average approximation (SAA). Both procedures use only the training
observations. For an observed origin state, destinations with no
observed transitions receive zero empirical probability. If an origin
state $e=(d,\ell)$ has no observed outgoing transitions, we use the
equal mixture of the empirical laws from the nearest observed starting states in the $\ell_1$ norm.

\medskip
\noindent
\textbf{Performance under limited training samples.}
\begin{figure}[t]
  \centering
  \includegraphics[width=\linewidth]{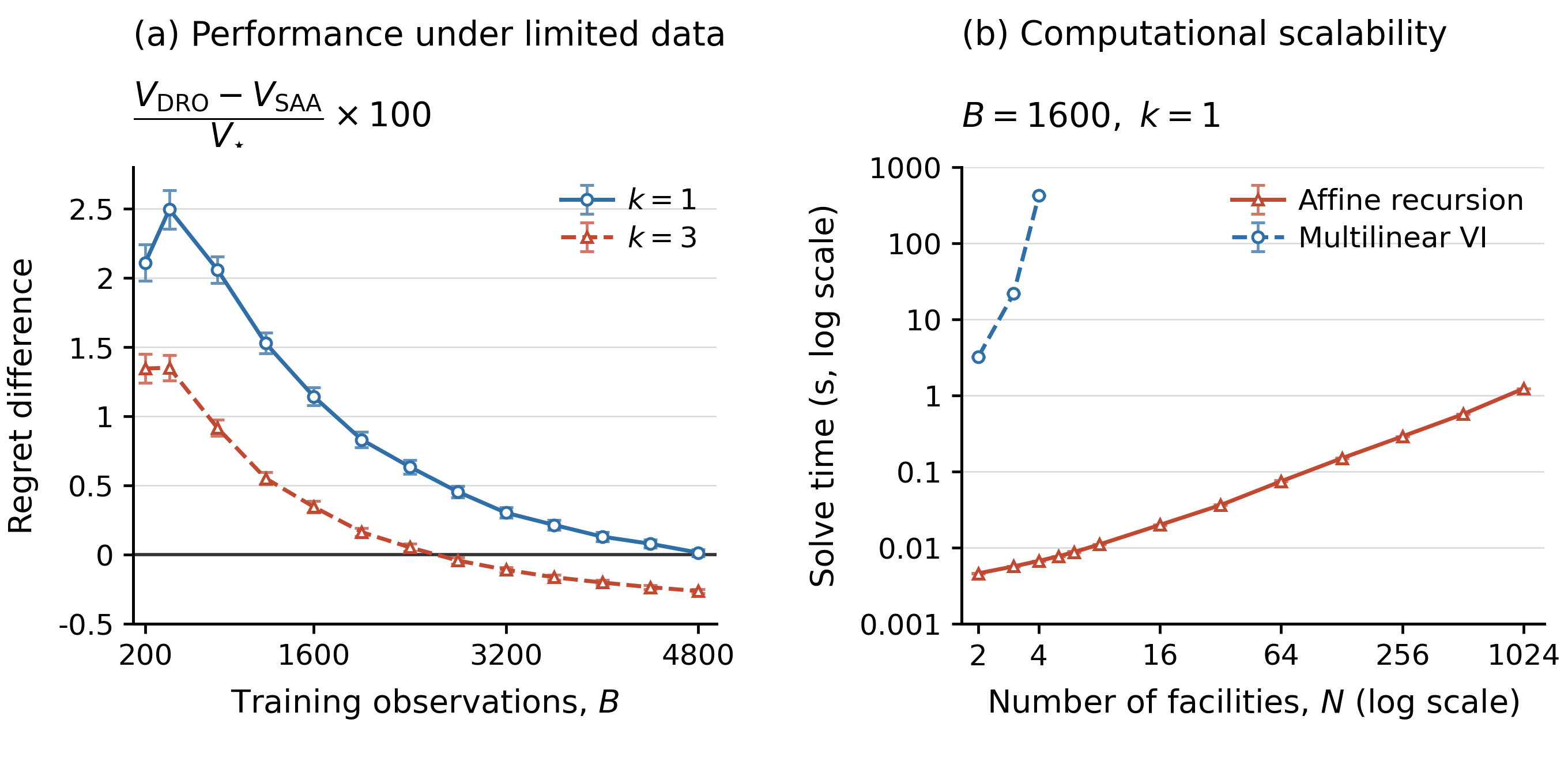}
  \caption{Performance under limited data and computational scalability.
  (a) Mean regret difference
  $(V_{\mathrm{DRO}}-V_{\mathrm{SAA}})/V_\star \times 100$.
  (b) Runtime for the same  DRO model, with both solvers meeting
  the 1\% initial-value and  value-error targets.
  The runtime axis is logarithmic.}
  \label{fig:regret-scalability}
\end{figure}
Let $V_{\mathrm{DRO}}$ and $V_{\mathrm{SAA}}$ denote the profits of
the policies learned by DRO and SAA, evaluated under the true
population model, and let $V_\star$ denote the oracle-optimal profit. Figure~\ref{fig:regret-scalability}(a) shows the benefit and cost of robustness by plotting  $[V_{\mathrm{DRO}} - V_{\mathrm{SAA}}]/V_\ast \times 100$. Error bars are paired, pointwise 95\% confidence intervals across 200 training histories. With greater depletion variability
($k=1$), DRO reduces mean regret by $2.11$ percentage points at
$B=200$. Its advantage diminishes with larger sample availability: for $k=3$, the ordering reverses between $B=2400$ and $2800$, whereas for $k=1$ the DRO model remains advantageous or competitive until $B=4800$. The experiments also reveal considerable sample savings from robustness. For $k=1$, DRO first achieves mean regret below $1\%$ at $B=2400$, compared with $B=3600$ for SAA; for $k=3$, the corresponding sample sizes are $1600$ and $2000$. Thus, the first qualifying tested sample sizes are approximately $33\%$ and $20\%$ smaller for DRO. These comparisons refer to mean regret across training histories and the tested sample size grid $B \in \{ 200, 400, \ldots, 4800\}$.

\noindent
\textbf{Computational scalability.} For this scalability study, we consider upto $N = 1024$ facilities and  couple the capacity dynamics across facilities by transferring 10\% of each facility’s unused capacity to the next facility on a directed ring. Figure~\ref{fig:regret-scalability}(b) compares the computational scalability of solving the affine recursion with grid-based backward dynamic programming using multilinear interpolation \citet{num:johnson1993}, adapted to solve the same fitted DRO model from $B=1600$ observations, featuring capacity depletion distributions with parameter $k = 1$. Affine runtime grows approximately linearly over the tested range, reaching $1.24$ seconds for $N=1024$ facilities. At $N=4$ facilities, the affine recursion takes $0.0067$ seconds, compared with $425$ seconds for multilinear value iteration (VI), for meeting the same accuracy target. The multilinear sweep was stopped after $N=4$ under the prescribed runtime limit of 1000 seconds.

\noindent 
\textbf{Robustness to distributional shifts.} Freezing the policies trained under conditional independence between the depletion coefficients $\xi_t$ and $E_{t+1}$ given $E_t,$ we now evaluate them under distributions with dependence shift: Specifically, letting $\rho$ denote the  correlation of a Gaussian copula linking capacity depletion to market activity $D_{t+1},$ we consider test distributions indexed by $\rho\in\{-0.8,-0.6,\ldots,0.8\}.$ Note that positive $\rho$ associates greater depletion with stronger future markets. The exogenous transition matrix and depletion marginals conditional on the current regime remain unchanged, as do rewards and the  initial distribution. Regret is measured against the oracle optimum for each test distribution.
\begin{figure}[t]
  \centering
  \includegraphics[width=\linewidth]{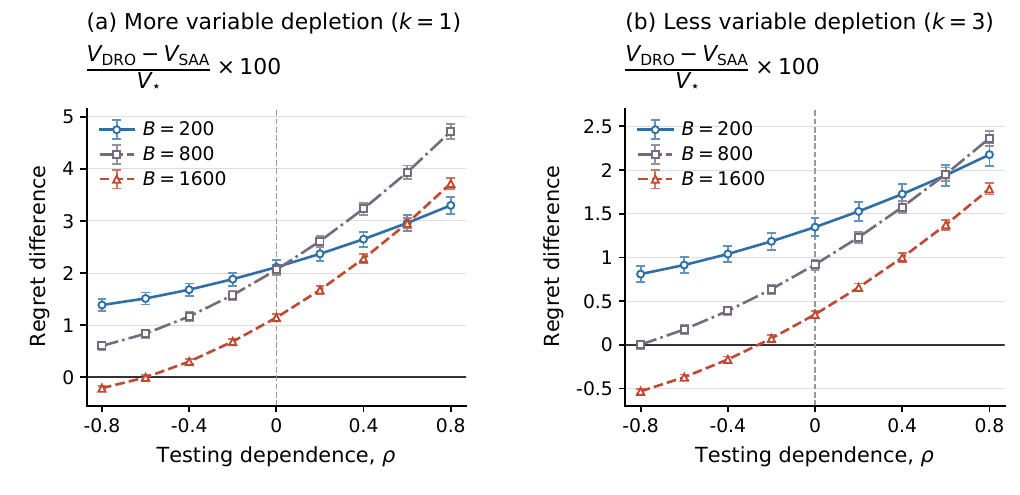}
  \caption{Performance under distributional drift when featuring
  capacity depletion distributions with (a)  more variability ($k=1$); and (b) less variability ($k=3$).   
  Policies trained at $\rho=0$ remain fixed, and hence the dashed vertical lines  mark no distribution shift. }
  \label{fig:distributional-drift}
\end{figure}

Figure~\ref{fig:distributional-drift} shows that DRO's advantage
increases with $\rho$ across the tested sample sizes. Error bars show paired, pointwise 95\% confidence intervals across 200 training histories. At $B=1600$ and $\rho=0.8$, DRO reduces mean regret from $5.39\%$ to $1.67\%$
for $k=1$, and from $2.64\%$ to $0.86\%$ for $k=3$. These gains
of $3.72$ and $1.78$ percentage points exceed the corresponding
no-shift gains of $1.15$ and $0.35$ points. The benefit depends on
the direction of drift: at $\rho=-0.8$ and the same sample size $B$, DRO
instead incurs milder additional regrets of $0.21$ and $0.53$ percentage point than SAA, respectively. Thus 
DRO may  incur a modest cost under favorable dependence, while offering significantly greater protection under adverse dependence, when greater depletion coincides with more valuable future markets ($\rho>0$).

\section{Proofs of the main results}
\label{sec:proofs}
This section presents the proofs carrying the main structural ideas behind
the dynamic-programming and affine-optimality results in
Sections~\ref{sec:control-formulation}--\ref{sec:affine-optimality}. Technical regularity,
counterexample, and reformulation arguments are collected in the appendices.

\subsection{The dynamic programming principle}
\label{sec:proof-dpp}

\subsubsection*{Proof of Proposition~\ref{prop:DPP}}
Set $\widehat v_0:=v_0$ and
$\widehat v_\tau:=\T(\widehat v_{\tau-1})$ for $\tau\in[T]$.
Since $v_0$ is continuous,
Lemma~\ref{lem:robust-expectation-regularity} implies
inductively that each $\widehat v_\tau$ is finite and
continuous and that both Bellman optimizations admit
measurable optimizing selections.

We apply the backward-induction argument of
\citet[Proposition~2.1]{SHAPIRO_LI_ORL} with state $(s,e)$
and rewards in place of costs.
Lemma~\ref{lem:robust-expectation-regularity} supplies
the required one-step regularity for our state-dependent
action sets, while
Assumption~\ref{assume:cond-indep} supplies the conditional
transition law. For each $j\in[T]$, Lemma~\ref{lem:robust-expectation-regularity}
provides measurable selections
\[
\begin{aligned}
    a_j^\ast(s,e)
    &\in\operatorname*{arg\,max}_{a\in\mathcal A_{s,e}}
    \bigl\{r(s,e,a)+\gamma\HH(\widehat v_{j-1})(s,e,a)\bigr\},\\
    q_j(s,e,a)
    &\in\operatorname*{arg\,min}_{Q\in\mathcal Q(e)}
    \E_Q\!\left[
        \widehat v_{j-1}
        \bigl(W^ss+W^aa+W^o,F(e,U)\bigr)
    \right].
\end{aligned}
\]
Then define
\[
    \pi_t^\ast(s,e):=a_{_{T-t}}^\ast(s,e),
    \qquad
    \theta_t^\pi(\,\cdot\mid s,e)
    :=q_{_{T-t}}\bigl(s,e,\pi_t(s,e)\bigr),
    \quad t=0,\ldots,T-1.
\]
Measurability and feasibility of the selections ensure
that $\pi^\ast\in\Pi$ and $\theta^\pi\in\Theta$ for
every $\pi\in\Pi$. By the definitions of $a_j^\ast$, $q_j$, and $\widehat v_j$,
for every $(s,e)$ and $j\in[T]$,
\[
\begin{aligned}
    &r(s,e,a_j^\ast(s,e))
    +\gamma\E_Q\!\left[
        \widehat v_{j-1}
        \bigl(W^ss+W^aa_j^\ast(s,e)+W^o,F(e,U)\bigr)
    \right]
    \ge \widehat v_j(s,e)
    &&\forall Q\in\mathcal Q(e),\\
    &r(s,e,a)
    +\gamma\E_{q_j(s,e,a)}\!\left[
        \widehat v_{j-1}
        \bigl(W^ss+W^aa+W^o,F(e,U)\bigr)
    \right]
    \le \widehat v_j(s,e)
    &&\forall a\in\mathcal A_{s,e}.
\end{aligned}
\]
Iterating these inequalities by conditional expectation
gives $v_T^{\pi^\ast}\ge\widehat v_T$ and
$v_T^\pi\le\widehat v_T$ for every $\pi\in\Pi$.
Applying the preceding argument to each horizon
$\tau\in[T]$ gives $v_\tau=\widehat v_\tau$.
Since $\widehat v_\tau=\T(\widehat v_{\tau-1})$,
this proves \eqref{eq:DPP}.

Finally, since $\sup_{a\in\mathcal A_{s,e}}\|a\|\le C(1+\|s\|)$ for a sufficiently large constant $C,$ 
compactness of $\W$ and boundedness of the reward
coefficients bound the absolute total return by
$C_T(1+\|S_0\|)$, uniformly over admissible policies. 
Since $\E_{P_0}\|S_0\|<\infty$, taking expectations
over the initial state in the preceding conditional
return bound proves that the expected value is finite and  $\pi^\ast$ is optimal for \eqref{DR-MDP-model}. \hfill $\Box$

\subsection{Proofs of affinity preservation and affine closure}
The following technical lemmas are repeatedly useful in the proofs of our main results. 
\begin{lemma}
\label{lem:column-expectation-continuity}
Suppose Assumption~\ref{assume:context-regularity} holds
and $e\mapsto\mathcal Q(e)$ is nonempty, weakly
compact-valued, and continuous.
For every continuous $h:\W\times\Omega\to\R$, the map
\[
    (e,Q)\longmapsto\E_Q[h(W,F(e,U))]
\]
is finite and jointly continuous on the graph of
$\mathcal Q$, with weak convergence in $Q$.
Minimizing or maximizing this expectation over
$\mathcal Q(e)$ attains an optimal value that is
continuous in $e$.
\end{lemma}

\begin{proof}
Fix $h$ and consider any $(e_k,Q_k)\to(e,Q)$ as $k \rightarrow \infty$ in the graph of $\mathcal Q$. Set
\[
    g_k(w,u):=h(w,F(e_k,u)),
    \qquad
    g(w,u):=h(w,F(e,u)).
\]
For finite $\Omega$, $e_k=e$ for all large $k$.
Otherwise, uniform continuity of $h$ and $F$ on
their compact domains gives
$\|g_k-g\|_\infty\to0$. Next, due to Assumption \ref{assume:context-regularity} and uniform $U$-marginal, the function $g$ is bounded and $Q$-almost everywhere continuous. Therefore the continuous mapping theorem
\cite[Theorem~2.7]{billingsley1999convergence}
and boundedness of $g$ therefore give
$\int g\,dQ_k\to\int g\,dQ$.
Consequently,
\[
    \left|\int g_k\,dQ_k-\int g\,dQ\right|
    \le
    \|g_k-g\|_\infty
    +\left|\int g\,dQ_k-\int g\,dQ\right|
    \longrightarrow0.
\]
Finiteness follows from boundedness of $h$ on
$\W\times\Omega$.
Berge's maximum theorem
\cite[Theorem~17.31]{aliprantis2006infinite},
applied to the expectation and its negative, gives
attainment of both optimal values and their continuity
in $e$.
\end{proof}

\begin{lemma}
\label{lem:column-laws-joint}
Suppose Assumption~\ref{assume:rectangular-support} holds
and $\mathcal Q(e)$ is column-wise marginally decomposable
in the sense of
Definition~\ref{def:column-marginal-decomposability}.
Then, for any $Q_1,\ldots,Q_p\in\mathcal Q(e)$,
there exists $Q\in\mathcal Q(e)$ such that
$\operatorname{Law}_{Q}(W_{\cdot j},U)=
    \operatorname{Law}_{Q_j}(W_{\cdot j},U),$ for all $j \in [p].$
\end{lemma}

\begin{proof}
The $(W_{\cdot j},U)$-marginals of $Q_j$ share the
uniform $U$-marginal.
Repeated application of the gluing lemma
\cite[Chapter~1]{villani2009optimal}
gives a joint law $Q$ on
$\prod_{j=1}^p\W_j\times[0,1]$ preserving these marginals.
Assumption~\ref{assume:rectangular-support} identifies
this space with $\W\times[0,1]$.
Moreover, $\operatorname{Law}_{Q}(W_{\cdot j})=\operatorname{Law}_{Q_j}(W_{\cdot j}) \in \mathcal{Q}_j(e)$ for all  $j \in [p]$ and $U \sim \text{Unif}[0,1].$ Definition~\ref{def:column-marginal-decomposability}
then  gives $Q\in\mathcal Q(e)$.
\end{proof}

\subsubsection*{Proof of Theorem~\ref{thm:affine-continuation}}
\label{sec:proof-continuation-affinity}
\begin{proof}
Fix $v(s,e)=f(e)s+g(e)\in\vaff$, $e\in\Omega$, and an
action orthant $\mathcal O$. The definition of columnwise-decomposable moment functions in Definition~\ref{defn:decomp-moments} and Assumptions \ref{assume:ambiguity-set},\ref{assume:rectangular-support} imply that
$\mathcal Q(e)$ is column-wise marginally decomposable in
the sense of Definition~\ref{def:column-marginal-decomposability},
with nonempty marginal families by
Lemma~\ref{lem:ambiguity-set-regularity}. For each $j\in[p]$, define
\[
    L_j(Q):=
    \mathbb E_Q\!\left[f(F(e,U))W_{\cdot j}\right],
    \qquad \text{ for } Q\in\mathcal Q(e).
\]
By Lemmas~\ref{lem:ambiguity-set-regularity}
and~\ref{lem:column-expectation-continuity},
applied to $h_j(w,x)=f(x)w_{\cdot j}$,
and the definition of the operators $\mathcal{R}_j(f,e)$ in \eqref{eq:DRO-operator}, we may choose $Q_j\in\mathcal Q(e)$ such that
\begin{align}
    L_j(Q_j)=:\rho_j=
    \begin{cases}
        \mathcal R_j(f,e),
        & \text{ if } j\in[n]\cup\{p\},\\
        \mathcal R_j(f,e),
        & \text{ if } j=n+k,\quad a_k\geq0 \text{ on }\mathcal O,\\
        -\mathcal R_j(-f,e),
        & \text{ if } j=n+k,\quad a_k\leq0 \text{ on }\mathcal O,
    \end{cases}
    \label{eq:coefficients-proof-1}
\end{align} 
where $k\in[m]$ for the cases corresponding to the action-columns.

By Lemma~\ref{lem:column-laws-joint}, there exists
$Q^\ast\in\mathcal Q(e)$ preserving the
$(W_{\cdot j},U)$-marginal of each $Q_j$; hence
$L_j(Q^\ast)=\rho_j$ for every $j\in[p]$.
For every feasible $(s,e,a)$ with $a\in\mathcal O$,
the choices of $Q_j$ give
\[
    \sum_{j=1}^n s_jL_j(Q)
    +\sum_{k=1}^m a_kL_{n+k}(Q)+L_p(Q)
    \geq
    \sum_{j=1}^n s_j\rho_j
    +\sum_{k=1}^m a_k\rho_{n+k}+\rho_p,
    \qquad \forall Q\in\mathcal Q(e),
\]
with equality at $Q^\ast$.
Therefore, \eqref{eq:robust-continuation-op} and the
uniform $U$-marginal in \eqref{eq:mom-ambiguity-set} yield
\begin{equation}
        \HH(v)(s,e,a)
    =
    \int_0^1 g(F(e,u))\,\mathrm du
    +\sum_{j=1}^n s_j\rho_j
    +\sum_{k=1}^m a_k\rho_{n+k}+\rho_p.
    \label{eq:Hv-inter-exp}
\end{equation}
The coefficients depend only on $v,e,\mathcal O$,
proving the claimed affinity.
\end{proof}

\subsubsection*{Proof of Theorem~\ref{thm:closure-Bellman-Operator}}
\label{sec:proof-affine-closure}
Fix $v(s,e)=f(e)s+g(e)\in\vaff$.
We first establish affinity of $\T(v)$ in the endogenous
system state $s$. Following the representation\eqref{eq:Hv-inter-exp}, coefficient \eqref{eq:coefficients-proof-1}, and the nonnegativity of feasible actions in \eqref{eq:decomposable-action-space},
\begin{equation*}
        \HH(v)(s,e,a)
    =
    \int_0^1 g(F(e,u))\,\mathrm du
    +\sum_{j=1}^n s_j\mathcal R_j(f,e)
    +\sum_{i=1}^n \mathcal R^{a_i}(f,e)a^i
    +\mathcal R_p(f,e)
\end{equation*}
for every feasible $(s,e,a)$, where $a^i$ corresponds to the
$i$-th block in \eqref{eq:decomposable-action-space}.
Substituting this expansion and the affine reward
\eqref{eq:affine_mdp_rewards} gives 
\begin{equation}
r(s,e,a)+\gamma\HH(v)(s,e,a)
    =
    \alpha(e)s+\beta(e)
    +\sum_{i=1}^n q^i(e)a^i,
    \label{eq:Hv-inter-2}
\end{equation}
where
\begin{align*}
    \alpha(e)
    &:=
    r^s(e)+\gamma
    \bigl[\mathcal R_1(f,e),\ldots,\mathcal R_n(f,e)\bigr],\\
    \beta(e)
    &:=
    r^o(e)
    +\gamma\int_0^1 g(F(e,u))\,\mathrm du
    +\gamma\mathcal R_p(f,e), \text{ and }\\
    q^i(e)
    &:=
    r^{a_i}(e)+\gamma\mathcal R^{a_i}(f,e),
    \qquad i\in[n].
\end{align*}

Next, to perform the maximization over the action space in the definition of $\T(v)$, define 
$\mathcal X^i:=\{z\in\mathbb R^{m_i}:B^iz\leq d^i\}.$
Assumption~\ref{assume:state-action-regularity} and
\eqref{eq:decomposable-action-space}--\eqref{eq:decomposed-action-space},
applied with $s_i=1$, imply that $\mathcal X^i$ is
nonempty and bounded.
Since $\mathcal X^i$ is nonempty and bounded,
$\{z:B^iz\leq0\}=\{0\}$: otherwise, for any
$x\in\mathcal X^i$ and nonzero $z$ satisfying $B^iz\leq0$,
the ray $\{x+tz:t\geq0\}$ would lie in $\mathcal X^i$.
As a result, \eqref{eq:decomposed-action-space} gives
\[
    \mathcal A^i_{s_i,e}
    =
    x_0^i(e)+[s_i+c_0^i(e)]\mathcal X^i
\]
also when $s_i+c_0^i(e)=0$.
Since $s_i+c_0^i(e)\geq0$, denoting
$\kappa_i(e):=\max_{z\in\mathcal X^i}q^i(e)z$ yields
\[
    \max_{a^i\in\mathcal A^i_{s_i,e}}q^i(e)a^i
    =
    q^i(e)x_0^i(e)+[s_i+c_0^i(e)]\kappa_i(e).
\]
Thus the Cartesian-product structure in
\eqref{eq:decomposable-action-space} and the Bellman
definition \eqref{eq:r-Bellman-op} imply
\begin{equation}
    \T(v)(s,e)
    =
    \alpha(e)s+\beta(e)
    +\sum_{i=1}^n
    \left[
        q^i(e)x_0^i(e)
        +[s_i+c_0^i(e)]\kappa_i(e)
    \right].
    \label{eq:Tv-affine-exp}
\end{equation}
which is affine in $s$.

We next conclude this proof by establishing continuity
of the affine coefficients in $e$.
By Lemma~\ref{lem:robust-expectation-regularity},
$\T(v)$ is continuous.
Its intercept $\T(v)(0,e)$ and its slopes
$\T(v)(u_i,e)-\T(v)(0,e)$, where $u_i$ is the
$i$th coordinate vector, are therefore continuous in $e$.
Hence $\T(v)\in\vaff$, proving closure as defined in
Definition~\ref{defn:affine-closure}. \hfill $\Box$

\subsubsection*{Proof of Theorem~\ref{thm:worst_case_value_fn}}
\label{sec:proof-affine-optimality}
The terminal value in \eqref{eq:terminal-reward} belongs to
$\vaff$. Proposition~\ref{prop:DPP} and
Theorem~\ref{thm:closure-Bellman-Operator} therefore give,
by induction,
\[
    v_\tau=\T(v_{\tau-1})\in\vaff,
    \qquad \tau\in[T],
\]
thereby readily proving the optimal value function sequence to be affine, as in  \eqref{eq:affine-optimal-policy-value},  with continuous coefficients $f_\tau,g_\tau$.

Fix $\tau\in[T]$.
Applying \eqref{eq:Hv-inter-2} to
$v_{\tau-1}(s,e)=f_{\tau-1}(e)s+g_{\tau-1}(e)$ gives
\[
    r(s,e,a)+\gamma\HH(v_{\tau-1})(s,e,a)
    =
    \alpha_\tau(e)s+\beta_\tau(e)
    +\sum_{i=1}^n q_\tau^i(e)a^i,
\]
where substitution into the coefficients specified
following \eqref{eq:Hv-inter-2} yields
\begin{align*}
    [\alpha_\tau(e)]_i
    &=
    r_i^s(e)+\gamma\mathcal R_i(f_{\tau-1},e),
    \qquad i\in[n],\\
    \beta_\tau(e)
    &=
    r^o(e)
    +\gamma\int_0^1 g_{\tau-1}(F(e,u))\,\mathrm du
    +\gamma\mathcal R_p(f_{\tau-1},e),\\
    q_\tau^i(e)
    &=
    r^{a_i}(e)+\gamma\mathcal R^{a_i}(f_{\tau-1},e),
    \qquad i\in[n].
\end{align*}

Since $v_\tau = \T(v_{\tau-1})$ due to the DPP,  
apply \eqref{eq:Tv-affine-exp} to $v_{\tau-1}(s,e)=f_{\tau-1}(e)s+g_{\tau-1}(e)$.
The definitions of $q_\tau^i$ and $\kappa_\tau^i$ in the statement of Theorem \ref{thm:worst_case_value_fn} 
give $q^i=q_\tau^i$ and $\kappa_i=\kappa_\tau^i$.
Consequently, comparing coefficients in
$v_\tau=\T(v_{\tau-1})$ gives
\begin{align*}
    [f_\tau(e)]_i
    =[\alpha_\tau(e)]_i+\kappa_\tau^i(e), \quad \text{ and } \quad 
    g_\tau(e)
    =\beta_\tau(e)+\sum_{i=1}^n
    \left[
        q_\tau^i(e)x_0^i(e)
        +c_0^i(e)\kappa_\tau^i(e)
    \right], 
\end{align*}
thereby proving  the coefficient recursion in \eqref{eq:affine-f-recursion}--\eqref{eq:affine-g-recursion}. \hfill $\Box$

\subsection*{Proof of Corollary~\ref{cor:affine-optimal-policy}}
For Corollary~\ref{cor:affine-optimal-policy},
Lemmas~\ref{lem:ambiguity-set-regularity}
and~\ref{lem:column-expectation-continuity},
applied to $h_j(w,x)=f_{\tau-1}(x)w_{\cdot j}$,
imply continuity of
$e\mapsto\mathcal R_j(f_{\tau-1},e)$.
Together with Assumption~\ref{assume:context-regularity},
this implies continuity of $q_\tau^i$.

Enumerate the vertices of $\mathcal X^i$ as
$z^{i,1},\ldots,z^{i,N_i}$.
Choose $z_\tau^{i,*}(e)$ as the lowest-index vertex
maximizing $q_\tau^i(e)z^{i,k}$ over $k\in[N_i]$.
A linear functional on the nonempty compact polytope
$\mathcal X^i$ attains its maximum at a vertex,
so this selection attains $\kappa_\tau^i(e)$.
It is measurable because the finitely many scores
$e\mapsto q_\tau^i(e)z^{i,k}$ are continuous.

The scaling identity $ \mathcal A^i_{s_i,e}
    =
    x_0^i(e)+[s_i+c_0^i(e)]\mathcal X^i$ shows that
\[
    a_\tau^{i,*}(s,e)
    =
    x_0^i(e)+[s_i+c_0^i(e)]z_\tau^{i,*}(e)
\]
is feasible and attains the $i$-th block maximum,
including when $s_i+c_0^i(e)=0$.
The assumptions on $x_0^i,c_0^i$ in
Theorem~\ref{thm:closure-Bellman-Operator}
also ensure measurability of $a_\tau^{i,*}$.
By \eqref{eq:decomposable-action-space},
the assembled action $a_\tau^*$ maximizes
the Bellman objective.
Proposition~\ref{prop:DPP} therefore implies that
\[
    \pi_t^*(s,e):=a_{T-t}^*(s,e),
    \qquad t=0,\ldots,T-1,
\]
is an optimal deterministic Markov policy.
Each $\pi_t^*$ is affine in $s$, proving
Corollary~\ref{cor:affine-optimal-policy}.
\hfill $\Box$

\textbf{Acknowledgements:}
 The research of the second author is partially funded by the Anusadhan National Research Foundation grant CRG/2022/001510 titled "Enhancing Robustness of Markov Decision Processes".
\bibliographystyle{abbrvnat}
\bibliography{references}

 \newpage 
\appendix
\noindent 
\textbf{Appendix}
\section{Technical regularity arguments}
\label{sec:appendix-regularity}

\subsubsection*{Proof of Lemma \ref{lem:ambiguity-set-regularity}}
\textit{Step 1: Establishing compactness and non-emptiness of the ambiguity sets.}
Let $K:=\W\times[0,1]$ and let $\lambda$ denote the uniform
distribution on $[0,1]$.
Since $K$ is compact, $\mathcal P(K)$ is weakly compact
\cite[Theorem~5.1]{billingsley1999convergence}.
The marginal and moment restrictions defining $\mathcal Q(e)$
are closed, so $\mathcal Q(e)$ is compact.
It is nonempty by Assumption~\ref{assume:ambiguity-set}:
a law $\mu\in\mathcal P(\W)$ with
$\int G(w,e)\,\mu(\mathrm dw)=b(e)$ exists, and
$\mu\otimes\lambda\in\mathcal Q(e)$.

\noindent 
\textit{Step 2: Establishing continuity of the ambiguity sets.}
For finite $\Omega$, the correspondence $e\mapsto\mathcal Q(e)$ is automatically continuous without additional requirements.  When $\Omega$ is not finite, joint continuity of $G$ and continuity of
$b$ in Assumption \ref{assume:ambiguity-set}(b) imply that this correspondence has a closed graph.
Compactness of $\mathcal P(K)$ and the closed graph theorem \cite[Theorem~17.11]{aliprantis2006infinite}
therefore give upper hemicontinuity.

For lower hemicontinuity, we use the sequential characterization
\cite[Theorem~17.21]{aliprantis2006infinite}.
Specifically, fixing $e_k\to e$ and $Q\in\mathcal Q(e)$, we will exhibit $Q_k\in\mathcal Q(e_k)$ such that $Q_k\Rightarrow Q$. Let
\[
    m_k:=\int G(w,e_k)\,Q(\mathrm dw,\mathrm du),
    \qquad
    d_k:=b(e_k)-m_k\to0.
\]
When $d_k\ne0$, set
$\varepsilon_k:=\sqrt{\lVert d_k\rVert}$ and
$z_k:=m_k+d_k/\varepsilon_k$.
For all sufficiently large $k$, $\varepsilon_k<1$ and
\[
    z_k\in B_\rho(b(e_k))
    \subseteq
    \operatorname{conv}\{G(w,e_k):w\in\W\}.
\]
Choose $\mu_k\in\mathcal P(\W)$ with $\int G(w,e_k)\mu_k(\mathrm{d}w) = z_k$.
Then $Q_k:=(1-\varepsilon_k)Q
         +\varepsilon_k(\mu_k\otimes\lambda)
    \in\mathcal Q(e_k),$ and $
    Q_k\Rightarrow Q.$ 
If $d_k=0$, take $Q_k=Q$.
This proves lower hemicontinuity and hence continuity of
$e\mapsto\mathcal Q(e)$.

\subsubsection*{Proof of Lemma~\ref{lem:robust-expectation-regularity}}

\noindent
\textbf{a)} Let $J_v(s,e,a,Q)$ denote the expectation in
\eqref{eq:robust-continuation-op}. Consider any sequence $(s_k,e_k,a_k)\to(s,e,a)$ in $\mathsf D$ and $Q_k\Rightarrow Q$, with
$Q_k\in\mathcal Q(e_k)$ and $Q\in\mathcal Q(e),$ as $k \rightarrow \infty.$ Define
\[
    h_k(w,x):=v(w^ss_k+w^aa_k+w^o,x),
    \qquad
    h(w,x):=v(w^ss+w^aa+w^o,x).
\]
Boundedness of $\{(s_k,a_k)\}_{k \geq 1}$, compactness of $\W$ and $\Omega$,
and Assumption~\ref{assume:state-action-regularity}
ensure that the arguments to $v$ in these functions
lie in a common compact subset of $\R_+^n\times\Omega$.
Uniform convergence of $\{w^ss_k+w^aa_k+w^o\}_{k \geq 1}$ and uniform continuity of $v$ on this set therefore give $\|h_k-h\|_\infty\to0$. Then, Lemma~\ref{lem:column-expectation-continuity},
with correspondence regularity supplied by
Lemma~\ref{lem:ambiguity-set-regularity},
applied to the fixed continuous function $h$, gives
\[
\begin{aligned}
    &|J_v(s_k,e_k,a_k,Q_k)-J_v(s,e,a,Q)|\\
    &\quad\le
    \|h_k-h\|_\infty
    +\left|
        \E_{Q_k}[h(W,F(e_k,U))]
        -\E_Q[h(W,F(e,U))]
    \right|
    \longrightarrow0.
\end{aligned}
\]
Thus $J_v$ is finite and jointly continuous on its feasible
domain. Since $(s,e,a)\mapsto\mathcal Q(e)$ is nonempty, compact-valued, and continuous (see Lemma \ref{lem:ambiguity-set-regularity}), and $J_v$ is continuous on its graph, Berge's maximum theorem
\cite[Theorem~17.31]{aliprantis2006infinite},
applied to $-J_v$, implies that $\HH(v)$ is finite
and continuous on $\mathsf D$, with its infimum attained.

\noindent
\textbf{b)} 
The action sets are nonempty and compact by
Assumption~\ref{assume:state-action-regularity}.
Hoffman's bound (see \cite{hoffman1952approximate})  gives $H<\infty$, depending only on $A$, such that
\[
    d_{\mathrm H}(\mathcal A_{s,e},\mathcal A_{s',e'})
    \le H\bigl(
        \|B\|\|s-s'\|+\|c_e-c_{e'}\|
    \bigr),
\]
where $d_{\mathrm H}$ denotes Hausdorff distance.
Continuity of $e\mapsto c_e$ therefore gives continuity of the action correspondence $(s,e) \mapsto \mathcal A_{s,e}$. Since 
\[
    \T(v)(s,e)
    =
    \sup_{a\in\mathcal A_{s,e}}
    \bigl\{r(s,e,a)+\gamma\HH(v)(s,e,a)\bigr\}, 
\]
the objective is continuous on $\mathsf D$, and the action correspondence is nonempty, compact-valued, and continuous. Hence, with the application of Berge's maximum theorem once again (\cite[Theorem~17.31]{aliprantis2006infinite}), we have  $\T(v)$ is finite, continuous and that the supremum is attained at every $(s,e)$. 

Finally, both objectives in \eqref{eq:r-Bellman-op}--\eqref{eq:robust-continuation-op} admit continuous extensions from their
closed feasible graphs to the corresponding metric
product spaces. The measurable maximum theorem
\cite[Theorem~18.19]{aliprantis2006infinite}
therefore gives measurable minimizing and maximizing
selections, respectively, for
\eqref{eq:robust-continuation-op} and
\eqref{eq:r-Bellman-op}. \hfill $\Box$

\section{Proofs of the results on sharpness of column-wise decomposability}
\label{sec:appendix-counterexample}

\subsection{Proof of Proposition~\ref{prop:common-worst-law}}
\label{sec:proof-common-worst-law}
Fix $f,e$ and write
\[
    L_j(Q):=
    \mathbb E_Q[f(F(e,U))W_{\cdot j}],
    \qquad j\in[p].
\]
By the definition of $\mathcal{R}_j(f,e)$ in \eqref{eq:DRO-operator}, for every $z\in\mathbb R_+^p$,
\[
    \Phi(z)
    =\inf_{Q\in\mathcal Q(e)}\sum_{j=1}^p z_jL_j(Q)
    \geq\sum_{j=1}^p z_j\mathcal R_j(f,e).
\]
If $Q^\ast$ satisfies the relationship $\E_{Q^\ast}\!\left[f(F(e,U))W_{\cdot j}\right]
= \mathcal R_j(f,e)$ in \eqref{eq:columnwise-DRO-obj},
evaluation at $Q^\ast$ gives equality, proving linearity
on $\mathbb R_+^p$ and the asserted formula.

Conversely, suppose $\Phi$ agrees with a linear function
on $\mathbb R_+^p$.
Let $\mathbf e_j$ denote the $j$th coordinate vector and
$\boldsymbol{1}:=\sum_{j=1}^p\mathbf e_j$.
Linearity and \eqref{eq:DRO-operator} imply
\[
    \Phi(\boldsymbol{1})
    =\sum_{j=1}^p\Phi(\mathbf e_j)
    =\sum_{j=1}^p\mathcal R_j(f,e).
\]
By Lemmas~\ref{lem:ambiguity-set-regularity}
and~\ref{lem:column-expectation-continuity},
applied to $h(w,x)=f(x)w\boldsymbol{1}$,
there exists $Q^\ast\in\mathcal Q(e)$ attaining
$\Phi(\boldsymbol{1})$.
Consequently,
\[
    \sum_{j=1}^p
    \bigl[L_j(Q^\ast)-\mathcal R_j(f,e)\bigr]
    =
    \Phi(\boldsymbol{1})
    -\sum_{j=1}^p\mathcal R_j(f,e)
    =0.
\]
Each summand is nonnegative by \eqref{eq:DRO-operator},
so each is zero. This proves \eqref{eq:columnwise-DRO-obj}. \hfill $\Box$

\subsection{Verification for Example~\ref{eg:DR-Counter-example} and its extension in Section~\ref{sec:sharpness}}
Fix $c\in[3/16,5/16]$, put $\rho:=16c-4\in[-1,1]$, and let
$T:=2Z-1$. Thus $T$ is a Rademacher random variable and
$\bar Z=T/2$. For $a\geq0$, define
\[
    D_\rho(a):=a^2+2\rho a+1.
\]
Suppose first that $D_\rho(a)>0$, and let $R$ be a Rademacher random
variable independent of $T$. Set
\[
    \bar X
    :=
    -\frac{a+\rho}{4\sqrt{D_\rho(a)}}T
    +\frac{\sqrt{1-\rho^2}}{4\sqrt{D_\rho(a)}}R,
    \qquad
    \bar Y
    :=
    -\frac{1+\rho a}{4\sqrt{D_\rho(a)}}T
    -\frac{a\sqrt{1-\rho^2}}{4\sqrt{D_\rho(a)}}R.
\]
Independence and symmetry of $T$ and $R$ give
\[
    \E[\bar X]=\E[\bar Y]=0,
    \qquad
    \E[\bar X^2]=\E[\bar Y^2]=\frac1{16},
    \qquad
    \E[\bar X\bar Y]=\frac{\rho}{16}.
\]
Indeed, the numerators in the two variance calculations reduce to
$D_\rho(a)$, while the numerator in the covariance calculation is
$\rho D_\rho(a)$. Consequently, with $X=1/2+\bar X$ and
$Y=1/2+\bar Y$, we have $\E[XY]=1/4+\rho/16=c$. Moreover, each pair of
coefficients multiplying $(T,R)$ in $\bar X$ and $\bar Y$ has Euclidean
norm $1/4$. Hence the inequality between the $\ell_1$- and
$\ell_2$-norms gives
$|\bar X|,|\bar Y|\leq\sqrt2/4<1/2$, so $(X,Y)\in[0,1]^2$.

The construction also gives
\[
    a\bar X+\bar Y
    =-\frac{\sqrt{D_\rho(a)}}4T,
    \qquad
    \bar Z(a\bar X+\bar Y)
    =-\frac{\sqrt{D_\rho(a)}}8.
\]
On the other hand, the prescribed second moments imply
\[
    \E[(a\bar X+\bar Y)^2]
    =\frac{D_\rho(a)}{16}.
\]
Cauchy--Schwarz therefore bounds
$\E[\bar Z(a\bar X+\bar Y)]$ below by
$-\sqrt{D_\rho(a)}/8$, and the preceding construction attains this
bound. The only case in which $D_\rho(a)=0$ is $(\rho,a)=(-1,1)$.
Then the moment restrictions imply $\bar Y=-\bar X$ almost surely, so
$a\bar X+\bar Y=0$ and the same formula holds. We have thus proved
\[
    \frac32\inf_{Q\in\mathcal Q_c}
    \E_Q[(1+Z)(Xa+Y)]
    =
    \frac98(a+1)-\frac3{16}\sqrt{D_\rho(a)}.
\]
For $c=1/4$, we have $\rho=0$, and this is precisely the continuation
value displayed in Example~\ref{eg:DR-Counter-example}.

For general $c$, the part of the Bellman objective that depends on $a$
is
\[
    \psi_\rho(a)
    :=\frac18a-\frac3{16}\sqrt{D_\rho(a)}.
\]
When $|\rho|<1$, this function is strictly concave and
\[
    \psi_\rho'(a)
    =\frac18-\frac{3(a+\rho)}{16\sqrt{D_\rho(a)}}.
\]
The first-order condition is equivalent to
$a+\rho=(2/\sqrt5)\sqrt{1-\rho^2}$. Hence its maximizer over $a\geq0$
is
\[
    \kappa(\rho)
    =
    \left[-\rho+\frac2{\sqrt5}\sqrt{1-\rho^2}\right]_+.
\]
The same formula follows by direct inspection when $\rho=\pm1$.
Imposing $0\leq a\leq s$ yields
\[
    a_c^\ast(s,0)=\min\{s,\kappa(16c-4)\}.
\]
Finally, $\kappa(\rho)>0$ exactly when $\rho<2/3$. Hence the policy is
non-affine in $s$ for $c\in[9/48,14/48)$ and equals zero for
$c\in[14/48,15/48]$. At $c=1/4$, the formula reduces to
$a^\ast(s,0)=\min\{s,2/\sqrt5\}$, proving all the claims in both
examples. \hfill $\Box$

\section{Proofs for the results on tractable reformulations in Section \ref{sec:tractable_cases}}
\label{sec:appendix-tractability}

\subsubsection*{Proof of Proposition~\ref{prop:marginal-moment-specialization}}
Consider any fixed $(f,e,j)$ and use the assignments in the statement.
We aim to show
\[
    \left\{
        \operatorname{Law}_Q(F(e,U),W_{\cdot j}):
        Q\in\mathcal Q(e)
    \right\}
    =\mathcal Q,
\]
where $\mathcal Q$ is the ambiguity set in
\eqref{eq:marginal-moment-set} and $\mathcal{Q}(e)$ is as in Assumption \ref{assume:ambiguity-set}. 
For every $Q\in\mathcal Q(e)$, the induced law of
$(F(e,U),W_{\cdot j})$ has  marginal $\nu$ for $F(e,U)$
and satisfies the moment restrictions
$\E_Q[G_j(W_{\cdot j},e)]=b_j(e)$.
Thus this law belongs to $\mathcal Q$.

Conversely, let $\eta\in\mathcal Q$ and take a regular
conditional distribution of $Y$ given $E$ under $\eta$
\cite[Theorem~6.3]{kallenberg2002foundations}.
Draw $U$ uniformly and, conditionally on $U=u$,
draw $W_{\cdot j}$ from that conditional distribution
at $E=F(e,u)$.
Since $F(e,U)$ has law $\nu$, this gives
$\operatorname{Law}(F(e,U),W_{\cdot j})=\eta$.
Choose $Q^0\in\mathcal Q(e)$ using
Lemma~\ref{lem:ambiguity-set-regularity}.
Draw the remaining columns independently of
$(W_{\cdot j},U)$ and of one another, using their
respective marginals under $Q^0$.
The resulting full law satisfies every column's
moment restrictions, has uniform $U$-marginal,
and is supported on $\W\times[0,1]$ by rectangularity.
It therefore belongs to $\mathcal Q(e)$, proving
the reverse inclusion.

For a joint distribution $\eta$ of $(F(e,U),W_{\cdot j})$,
the column objective equals
$\int f(x)y\,\eta(\mathrm dx,\mathrm dy)
=\E_\eta[\varphi(E)^\top Y]$. The above established equivalence of distributional ambiguity sets  therefore proves
\eqref{eq:column-marginal-moment-dual}. \hfill $\Box$

\subsubsection*{Proof of Theorem~\ref{thm:dual}}
Let $\mathcal P_\nu
    :=
    \bigl\{
        Q\in\mathcal P(\Omega\times\mathcal Y):
        \operatorname{Law}_Q(E)=\nu
    \bigr\}.$ For establishing the dual formulation, we seek to apply 
\citet[Proposition~3.3]{shapiro2001duality} with underlying
set of probability measures $\mathcal P_\nu$, moment functions
$(1,G)$, target moments $(1,b)$, and objective
$(x,y)\mapsto-\varphi(x)^\top y$.

This set is nonempty and convex. Since $\Omega\times\mathcal Y$
is compact metric and the marginal map is weakly continuous,
$\mathcal P_\nu$ is a weakly closed subset of the weakly compact
space $\mathcal P(\Omega\times\mathcal Y)$, and hence is weakly
compact. The functions $(x,y)\mapsto G(y)$ and
$(x,y)\mapsto\varphi(x)^\top y$ are bounded and continuous,
and the moment-constrained problem is feasible by assumption.
Consequently, reversing the objective sign and eliminating the multiplier
for normalization gives
\begin{equation}
    \label{eq:dual-general-moments} 
        \inf_{Q\in\mathcal Q}\E_Q[\varphi(E)^\top Y]
    =
    \sup_{\alpha\in\R^\ell}
    \left\{
        \alpha^\top b
        +
        \inf_{Q\in\mathcal P_\nu}
        \E_Q[\varphi(E)^\top Y-\alpha^\top G(Y)]
    \right\}.
\end{equation}

To demonstrate that this supremum is attained when $b$ lies in the relative interior of $\operatorname{conv}G(\mathcal Y),$ note that $\bigl\{\E_Q[G(Y)]:Q\in\mathcal P_\nu\bigr\}
    =
    \operatorname{conv}G(\mathcal Y),$
since every vector in this convex hull is realized by
a law of $Y$ independent of $E\sim\nu$.
Hence $b$ lies in the relative interior of the attainable
moment set. Since the primal optimal value is finite, the
relative-interior dual-attainment criterion following
Proposition~3.4 of \citet{shapiro2001duality}, applied to
the probability-measure formulation~(3.3) therein,
gives attainment of the dual over $\alpha$.

Next, for each fixed $\alpha$, continuity of the integrand and
compactness of $\mathcal Y$ give a measurable minimizing
selection $y_\alpha:\Omega\to\mathcal Y$
\cite[Theorem~18.19]{aliprantis2006infinite}.
The pointwise lower bound, together with the law of
$(E,y_\alpha(E))$ for $E\sim\nu$, therefore gives
\begin{equation*}
    \inf_{Q\in\mathcal P_\nu}
    \E_Q[\varphi(E)^\top Y-\alpha^\top G(Y)]
    =
    \E_\nu\!\left[
        \min_{y\in\mathcal Y}
        \{\varphi(E)^\top y-\alpha^\top G(y)\}
    \right].   
\end{equation*}

Substituting this in \eqref{eq:dual-general-moments}  proves \eqref{eq:general-moment-dual}. Additionally, the existence of optimal dual multiplier $\alpha$ and the measurable selection $y_\alpha$ gives the attainment in \eqref{eq:general-moment-dual}.
\hfill $\Box$


\subsubsection*{Proof of Proposition~\ref{prop:minEXY_mae}}
By the feasibility conditions in
Example~\ref{eg:mv-support-amb-set}, there exists a law
of $Y$ on $\mathcal Y$ with the prescribed moments.
Its independent coupling with $E\sim\nu$ belongs to
$\mathcal Q$. Thus $\mathcal{Q}$ is nonempty. Apply Theorem~\ref{thm:dual} with moment functions
$y_i$ and $\vert y_i-\mu_i\vert$, $i\in\mathcal I$.
Separating the pointwise minimum across coordinates
and introducing $\lambda_{ix}$ gives the objective in
\eqref{eq:mad-lp}, with constraints
\[
\lambda_{ix}\leq
([\varphi(x)]_i-\alpha_i)y-\beta_i|y-\mu_i|
\quad\forall y\in[l_i,u_i].
\]

Since the right-hand side is affine on $[l_i,\mu_i]$
and $[\mu_i,u_i]$, it suffices to enforce the inequality
at $y=l_i,\mu_i,u_i$. 
The resulting finite LP in \eqref{eq:mad-lp} is feasible and has a finite optimal value, so its
maximum is attained.  \hfill$\Box$

\subsubsection*{Proof of Proposition~\ref{prop:minEXY_mv}}
Nonemptiness of $\mathcal{Q}$ follows from the feasibility conditions in
Example~\ref{eg:mv-support-amb-set}.
Apply Theorem~\ref{thm:dual} with moment functions
$y_i$ and $(y_i-\mu_i)^2$, $i\in\mathcal I$.
Separating the pointwise minimum across coordinates
and introducing $\lambda_{ix}$ gives the objective in
\eqref{eq:mean-variance-sdp}, with constraints
\[
    q_{ix}(y) :=\nu_x\left[
        ([\varphi(x)]_i-\alpha_i)y
        -\beta_i(y-\mu_i)^2
    \right]-\lambda_{ix}\geq0
    \qquad\forall y\in[l_i,u_i],
\]
for every $i\in\mathcal I$ and $x\in\Omega$.  Let $g_i(y):=(y-l_i)(u_i-y)$. Then $g_i(y)\geq0$
exactly when $y\in[l_i,u_i]$, and
\[
    g_i\!\left(\frac{l_i+u_i}{2}\right)
    =\frac{(u_i-l_i)^2}{4}>0.
\]
The S-lemma (see, for example, 
\cite[Lemma~D.3.4]
{natarajan2021optimization} and the discussion therein) 
 implies that $q_{ix}(\cdot)$ is nonnegative on
$[l_i,u_i]$ if and only if there exists $\tau_{ix}\geq0$
such that $q_{ix}(\cdot)-\tau_{ix}g_i(\cdot)$ is nonnegative on $\R$.
Since this polynomial has degree at most two, its
global nonnegativity is equivalent to the existence
of $A_{ix}\succeq0$ satisfying
\[
    q_{ix}(y)=
    \begin{bmatrix}1&y\end{bmatrix}A_{ix}
    \begin{bmatrix}1\\y\end{bmatrix}
    +\tau_{ix}(y-l_i)(u_i-y).
\]
Matching coefficients identifies $A_{ix}$ with the
matrix in \eqref{eq:mean-variance-sdp}, yielding exactly
the stated linear matrix inequalities. Thus $A_{ix}\succeq0$ is
equivalent to the displayed $2\times2$ linear matrix inequality. Summing
over $i\in\mathcal I$ and adding $D(\varphi)$ gives the result. 
\hfill $\Box$


\subsubsection*{Proof of Proposition~\ref{prop:complete-second-moment}}
Condition \eqref{eq:cm-nonempty} ensures that
$\mathcal Q$ is nonempty.
For any $Q\in\mathcal Q$, define
\[
    \Gamma_x:=
    \E_Q\!\left[
        \mathbf 1_{\{E=x\}}
        \begin{pmatrix}1\\Y_{\mathcal I}\end{pmatrix}
        \begin{pmatrix}1\\Y_{\mathcal I}\end{pmatrix}^{\!\top}
    \right],
    \qquad x\in\Omega.
\]
These matrices satisfy the constraints in
\eqref{eq:mean-crossmoment-conic}, and
\[
    \E_Q[\varphi(E)^\top Y]
    =
    D(\varphi)+
    \sum_{x\in\Omega}\sum_{i\in\mathcal I}
        \varphi_i(x)[\Gamma_x]_{0i}.
\]

Conversely, note that the set of generating matrices $\{\binom{1}{y}\binom{1}{y}^{\!\top}: y \in \mathcal Y_{\mathcal I}\}$ 
is compact, since it is the continuous image of the
compact set $\mathcal Y_{\mathcal I}$.
Every matrix in this set has upper-left entry equal
to one. Consequently, the convex conic hull of this
set is closed. Hence each feasible $\Gamma_x$
is the moment matrix of a finite nonnegative measure
$\eta_x$ on $\mathcal Y_{\mathcal I}$ with mass $\nu_x$.
Define
    \[Q(E=x,\ Y_{\mathcal I}\in B):=\eta_x(B)\] 
for every $x\in\Omega$ and Borel set
$B\subseteq\mathcal Y_{\mathcal I}$, and set
$Y_i=l_i$ for $i\notin\mathcal I$.
The matrix constraints give the prescribed marginal
and moments, so $Q\in\mathcal Q$, with the same
objective value.

Each slice
$\{\Gamma\in\mathcal M_2(\mathcal Y_{\mathcal I}):
[\Gamma]_{00}=\nu_x\}$ is compact.
Thus the feasible matrix set is nonempty and compact,
and its linear objective attains its minimum.
\hfill $\Box$

\subsubsection*{Proof of Theorem~\ref{thm:overlap_sdptheorem}}
\label{sec:proof-block-second-moments}
Let $\mathcal B$ denote the stated partition of $\mathcal I.$ For any $B \in \mathcal{B},$ write
$\mathcal Y_B:=\prod_{i\in B}[l_i,u_i]$ and
\[
    \mathcal K_B
    :=
    \operatorname{conv}\left\{
        \begin{pmatrix}1\\y_B\end{pmatrix}
        \begin{pmatrix}1\\y_B\end{pmatrix}^{\!\top}:
        y_B\in\mathcal Y_B
    \right\}.
\]

\noindent 
\textit{Step 1: Reformulating the full moment matrices in
\eqref{eq:mean-crossmoment-conic} with block moment matrices.}
For every $x\in\Omega^+:=\{x\in\Omega:\nu_x>0\},$ 
$B\in\mathcal B$, and the feasible moment matrices $\Gamma_x$  in
\eqref{eq:mean-crossmoment-conic}, define
\[
    z_{xB}
    :=\frac{1}{\nu_x}
       \bigl([\Gamma_x]_{0i}\bigr)_{i\in B},
    \qquad
    M_{xB}
    :=\frac{1}{\nu_x}
       \bigl([\Gamma_x]_{ik}\bigr)_{i,k\in B},
\]
which stand for the conditional moments $\mathbb E[Y_B\mid E=x]$ and $M_{xB}:=\mathbb E[Y_BY_B^\top\mid E=x]$ respectively. The corresponding normalized principal submatrices satisfy
\[
    \begin{pmatrix}
        1&z_{xB}^{\top}\\
        z_{xB}&M_{xB}
    \end{pmatrix}
    \in\mathcal K_B,
    \qquad x\in\Omega^+,\ B\in\mathcal B.
\]
Conversely, take any collection $(z_{xB},M_{xB})$
satisfying these memberships.
For each $(x,B)$, choose a probability law $\eta_{xB}$
on $\mathcal Y_B$ with first moment $z_{xB}$
and second moment $M_{xB}$.
Set $ Q(E=x,\mathrm dy_{_\mathcal I})
    :=
    \nu_x\prod_{B\in\mathcal B}\eta_{xB}(\mathrm dy_B),$ for every $x\in\Omega^+,$ and define 
\[
    \Gamma_x:=
    \nu_x\int_{\mathcal Y_{\mathcal I}}
    \begin{pmatrix}1\\y\end{pmatrix}
    \begin{pmatrix}1\\y\end{pmatrix}^{\!\top}
    Q(\mathrm dy \mid E = x),
    \qquad x\in\Omega^+,
\]
with $\Gamma_x=0$ when $\nu_x=0$.
Then $\Gamma_x\in\mathcal M_2(\mathcal Y_{\mathcal I})$,
$[\Gamma_x]_{00}=\nu_x$, and
\[
    [\Gamma_x]_{0i}=\nu_x[z_{xB}]_i,
    \qquad
    [\Gamma_x]_{ik}=\nu_x[M_{xB}]_{ik},
    \qquad i,k\in B.
\]
Every prescribed second moment involves indices in a
single block, and the objective uses only first moments.
Hence this completion preserves every entry used in
the constraints and objective of
\eqref{eq:mean-crossmoment-conic}.
Consequently, writing
$\varphi_B(x):=(\varphi_i(x))_{i\in B}$,
\eqref{eq:mean-crossmoment-conic} is equivalent to
the following block formulation:
\begin{align}
    \inf_{Q\in\mathcal Q}
    \mathbb E_Q[\varphi(E)^\top Y]
    =D(\varphi)+\min_{\{z_{xB},M_{xB}\}}\quad
    &\sum_{x\in\Omega^+}\nu_x
        \sum_{B\in\mathcal B}\varphi_B(x)^\top z_{xB}
    \notag\\
    \textnormal{s.t.}\quad
    &\sum_{x\in\Omega^+}\nu_x[z_{xB}]_i=\mu_i
    &&B\in\mathcal B,\ i\in B,
    \notag\\
    &\sum_{x\in\Omega^+}\nu_x[M_{xB}]_{ik}=C_{ik}
    &&B\in\mathcal B,\ (i,k)\in\mathcal E\cap(B\times B),
    \notag\\
    &\begin{pmatrix}
        1&z_{xB}^\top\\
        z_{xB}&M_{xB}
    \end{pmatrix}\in\mathcal K_B
    &&x\in\Omega^+,\ B\in\mathcal B.
    \label{eq:block-second-moment-comppositive}
\end{align}

\noindent
\textit{Step 2: Representing the block moment constraint \eqref{eq:block-second-moment-comppositive} by SDP constraints.}
Consider the following SDP:
\begin{align}
    \min_{\{z_{xB},M_{xB}\}}\quad
    &D(\varphi)+
    \sum_{x\in\Omega^+}\nu_x
        \sum_{B\in\mathcal B}
        \varphi_B(x)^\top z_{xB}
    \notag\\
    \textnormal{s.t.}\quad
    &\sum_{x\in\Omega^+}\nu_x[z_{xB}]_i=\mu_i
    &&B\in\mathcal B,\ i\in B,
    \notag\\
    &\sum_{x\in\Omega^+}\nu_x[M_{xB}]_{ik}=C_{ik}
    &&\substack{B\in\mathcal B,\\
        (i,k)\in\mathcal E\cap(B\times B),}
    \notag\\
    &\begin{pmatrix}
        1&z_{xB}^{\top}\\
        z_{xB}&M_{xB}
    \end{pmatrix}\succeq0
    &&x\in\Omega^+,\ B\in\mathcal B,
    \notag\\
    &\begin{aligned}
        l_i&\leq[z_{xB}]_i\leq u_i,\\
        [M_{xB}]_{ii}
        &\leq(l_i+u_i)[z_{xB}]_i-l_iu_i,
    \end{aligned}
    &&\substack{x\in\Omega^+,\ B\in\mathcal B,\\ i\in B,}
    \notag\\
    &\begin{aligned}
        [M_{xB}]_{ik}
        &\geq l_i[z_{xB}]_k+l_k[z_{xB}]_i-l_il_k,\\
        [M_{xB}]_{ik}
        &\geq u_i[z_{xB}]_k+u_k[z_{xB}]_i-u_iu_k,\\
        [M_{xB}]_{ik}
        &\leq l_i[z_{xB}]_k+u_k[z_{xB}]_i-l_iu_k,\\
        [M_{xB}]_{ik}
        &\leq u_i[z_{xB}]_k+l_k[z_{xB}]_i-u_il_k,
    \end{aligned}
    &&\substack{x\in\Omega^+,\ B\in\mathcal B,\\
        i,k\in B,\ i<k.}
    \label{eq:block-second-moment-sdp}
\end{align}
By the scalar first- and second-moment characterization
when $|B|=1$, and
\citet[Theorem~2 and its extension to rectangles on p.~39]
{AnstreicherBurer2010} when $|B|=2$,
the positive-semidefinite constraint and the subsequent
inequalities in \eqref{eq:block-second-moment-sdp}
are equivalent to $(z_{xB},M_{xB})$ being the first
and second moments of a probability law on $\mathcal Y_B$.
Step~1 therefore shows that
\eqref{eq:block-second-moment-sdp} and
\eqref{eq:mean-crossmoment-conic} have exactly the
same feasible objective values.
By Proposition~\ref{prop:complete-second-moment},
the minimum in \eqref{eq:block-second-moment-sdp}
is attained and equals
$\inf_{Q\in\mathcal Q}\E_Q[\varphi(E)^\top Y]$.

\noindent
\textit{Step 3: Bounding the formulation size.}
Each block contributes a constant number of variables
and constraints per context $x\in\Omega^+$.
Since $|\mathcal B|\leq|\mathcal I|$, the resulting SDP
has $O(|\mathcal I||\Omega|+|\mathcal E|)$ variables
and constraints, proving the asserted polynomial size.
\hfill $\Box$

\section{Proofs for the results on ambiguity sets beyond moments}

\subsubsection*{Proof of Theorem~\ref{thm:column-marginal-affinity}}
\label{sec:proof-column-marginal-affinity}
Fix $v(s,e)=f(e)s+g(e)\in\vaff$, $e\in\Omega$,
and an action orthant $\mathcal O$.
The nonempty marginal families in
Definition~\ref{def:column-marginal-decomposability}
and rectangular support ensure that $\mathcal Q(e)$
is nonempty: independent admissible column laws,
coupled independently with a uniform $U$, give a feasible distribution.
As in the proof of Theorem \ref{thm:affine-continuation}, define for $j\in[p]$, 
\[
    L_j(Q):=
    \E_Q[f(F(e,U))W_{\cdot j}],
    \qquad Q\in\mathcal Q(e).
\]
For $j\in[n]\cup\{p\}$, set
$\rho_j:=\inf_{Q\in\mathcal Q(e)}L_j(Q)$.
For each action column $n+k$, set
\[
    \rho_{n+k}:=
    \begin{cases}
        \displaystyle\inf_{Q\in\mathcal Q(e)}L_{n+k}(Q),
        &a_k\geq0\text{ on }\mathcal O,\\[1mm]
        \displaystyle\sup_{Q\in\mathcal Q(e)}L_{n+k}(Q),
        &a_k\leq0\text{ on }\mathcal O.
    \end{cases}
\]
These extrema are finite because $f$ is bounded
on finite $\Omega$ and $\W$ is compact.

Fix any feasible $(s,e,a)$ with $a\in\mathcal O$,
write $z=(s,a,1)$, and let $\varepsilon>0$.
Choose $Q_j^\varepsilon\in\mathcal Q(e)$, $j\in[p]$,
such that
\[
    \sum_{j=1}^p |z_j|
    \bigl|L_j(Q_j^\varepsilon)-\rho_j\bigr|
    \leq\varepsilon.
\]
Lemma~\ref{lem:column-laws-joint} supplies
$\widehat Q^\varepsilon\in\mathcal Q(e)$ preserving
the $(W_{\cdot j},U)$-marginal of each $Q_j^\varepsilon$.
Consequently,
$L_j(\widehat Q^\varepsilon)=L_j(Q_j^\varepsilon)$
for every $j\in[p]$. The definitions of $\rho_j$ give the lower bound below
for every feasible distribution, while evaluation at
$\widehat Q^\varepsilon$ gives the upper bound.  Thus
\[
    0\leq
    \HH(v)(s,e,a)
    -
    \left[
        \sum_{x\in\Omega}p_e(x)g(x)
        +\sum_{j=1}^p z_j\rho_j
    \right]
    \leq\varepsilon.
\]
Letting $\varepsilon\downarrow0$ gives an affine
representation of $\HH(v)$ on $\mathcal O$,
with coefficients depending only on $v,e,\mathcal O$.
Taking $\mathcal O=\R_+^m$ gives
$\rho_j
    =\inf_{Q\in\mathcal Q(e)}L_j(Q)
    =\mathcal R_j(f,e),$ for $j\in[p].$ 
Substituting these coefficients into the affine
representation proves
\eqref{eq:column-marginal-continuation}.
\hfill $\Box$

\subsubsection*{Proof of Theorem~\ref{thm:wasserstein-affine-optimality}}
\label{sec:proof-wasserstein-affinity}

\noindent
\textit{Step 1: Establishing the regularity  needed for invoking the proofs of Proposition \ref{prop:DPP} and Theorems \ref{thm:closure-Bellman-Operator}--\ref{thm:worst_case_value_fn}.}
Each Wasserstein ball $\mathcal Q_j(e)$ contains its
reference law and is weakly closed in the compact space
$\mathcal P(\W_j)$, so it is nonempty and weakly compact.
Independent reference column laws, coupled independently
with a uniform $U$, give a law in $\mathcal Q(e)$.
Continuity of marginal projections makes $\mathcal Q(e)$
a closed subset of $\mathcal P(\W\times[0,1])$,
and hence weakly compact.
Since $\Omega$ is finite, $e\mapsto\mathcal Q(e)$
is continuous.

For finite $\Omega$, nonemptiness, weak compactness,
continuity, and the uniform marginal distribution of $U$
are the only consequences of
Assumption~\ref{assume:ambiguity-set}
used in the proofs of
Lemma~\ref{lem:robust-expectation-regularity}
and Proposition~\ref{prop:DPP}.
The verification above therefore establishes the Bellman operator regularity and the DPP for the Wasserstein DRO model.
Combining this representation \eqref{eq:column-marginal-continuation} in Theorem \ref{thm:column-marginal-affinity} with Bellman operator regularity,
the DPP, and the assumed action geometry and terminal reward,
the proofs of
Theorems~\ref{thm:closure-Bellman-Operator}
and~\ref{thm:worst_case_value_fn}
and Corollary~\ref{cor:affine-optimal-policy}
give the recursions
\eqref{eq:affine-f-recursion}--\eqref{eq:affine-g-recursion}
and the stated optimal affine policy.

\noindent
\textit{Step 2: Dual reformulation of the column operator.}
Fix $e\in\Omega$ and $j\in[p]$.
The joint-law identification in
Proposition~\ref{prop:marginal-moment-specialization}
extends to the present column family $\mathcal Q_j(e)$:
its proof uses the moment restrictions only to specify
the admissible column marginals.
Thus $\mathcal R_j(f,e)$ is the infimum of
$\E[f(X)W_{\cdot j}]$ over joint laws on
$\Omega\times\W_j$ with
$\operatorname{Law}(X)=p_e$ and
$\operatorname{Law}(W_{\cdot j})\in\mathcal Q_j(e)$.

Apply \citet[Proposition~3.3]{shapiro2001duality},
with the objective sign reversed, to dualize
the constraints $\P(X=x)=p_e(x)$, $x\in\Omega$.
The underlying set of joint distributions whose
$W_{\cdot j}$-marginal belongs to $\mathcal Q_j(e)$
is nonempty, convex, and weakly compact.
The objective and marginal-indicator functions
are bounded and continuous, and the constraints
are feasible under
$p_e\otimes Q_j^{\mathrm{ref}}(e)$.
For $\psi\in\R^{|\Omega|}$, write
\[
    h_\psi(w_j)
    :=\min_{x\in\Omega}\{f(x)w_j-\psi_x\}.
\]
Since $\Omega$ is finite, the pointwise minimum
admits a measurable minimizing choice.
Consequently,
\[
    \mathcal R_j(f,e)
    =
    \sup_{\psi\in\R^{|\Omega|}}
    \left\{
        \sum_{x\in\Omega}p_e(x)\psi_x
        +
        \inf_{Q_j\in\mathcal Q_j(e)}
        \E_{Q_j}[h_\psi(W_{\cdot j})]
    \right\}.
\]

For each $\psi$, $h_\psi$ is bounded and continuous
on compact $\W_j$.
Applying the optimal-transport duality of
\citet[Theorem~1]{blanchet2019quantifying}
(see also \citet[Theorem~1]{gao2023wasserstein})
to $-h_\psi$ and reversing the objective sign gives
\[
    \inf_{Q_j\in\mathcal Q_j(e)}
    \E_{Q_j}[h_\psi(W_{\cdot j})]
    =
    \sup_{\rho\geq0}
    \left\{
        -\rho\delta_j(e)^r
        +
        \E_{Q_j^{\mathrm{ref}}(e)}
        \left[
            \min_{w_j\in\W_j}
            \{h_\psi(w_j)+\rho\|w_j-W_{\cdot j}\|^r\}
        \right]
    \right\}.
\]
Combining the two suprema and substituting
the definition of $h_\psi$ proves the stated dual reformulation.
\hfill $\Box$

\subsubsection*{Proof of Theorem~\ref{thm:kl-affine-optimality}}
\label{sec:proof-kl-affinity}

For every $(e,j)$, the KL ball $\mathcal Q_j(e)$
contains $Q_j^{\mathrm{ref}}(e)$ and is convex and
weakly compact, by convexity and weak lower
semicontinuity of relative entropy and compactness
of $\mathcal P(\W_j)$. Hence  $\mathcal Q(e)$ is nonempty and weakly compact as well, following the same reasoning in Step~1 of the proof of
Theorem~\ref{thm:wasserstein-affine-optimality}. 
Since $\Omega$ is finite, $e\mapsto\mathcal Q(e)$
is continuous.
The Bellman-regularity and DPP arguments in that
step, together with the continuation representation
in Theorem~\ref{thm:column-marginal-affinity},
therefore give the stated affine recursions and
optimal policy.

For the dual representation, Step~2 of the proof of
Theorem~\ref{thm:wasserstein-affine-optimality}
applies with the present column family $\mathcal Q_j(e)$,
replacing the optimal-transport duality by the KL-ball
duality of \citet[Theorems~1--2]{hu2012kullback}
(see also \citet{bental2013uncertainprobabilities}
for the finite-support formulation),
applied to $-h_\psi$.
This gives the stated dual representation.
\hfill $\Box$

\end{document}